\documentclass{article}
\usepackage{graphicx} %inserting images
\usepackage{amsmath} %math formatting
\usepackage{amssymb} %math symbols
\usepackage{amsthm} %math theorems and proofs
\usepackage{tikz} %tikz pictures
\usepackage[pdfa]{hyperref} %hyperlinks in document
\usepackage{booktabs} %table formatting

\newtheorem{theorem}{Theorem}[section]

\newtheorem{proposition}[theorem]{Proposition}
\newtheorem{lemma}[theorem]{Lemma}

\definecolor{MathematicaOrange}{rgb}{0.880722,0.611041,0.142051}

\title{Parameterization of lozenge tiling limit shapes using polynomials and elliptic functions}
\author{Mattias Eriksson}
\begin{document}

%\maketitle
\begin{center}
    \parbox{0.96\textwidth}{\centering\LARGE{Limit shapes of lozenge tilings via the reduced parameterization}\par
    }\\[16pt]
    \large{Mattias Eriksson}\\[6pt]
    \small{\r{A}bo Akademi University}\\
    \small{Turku, Finland}\\
    \small{mattias.a.eriksson@abo.fi}\par
\end{center}

\begin{abstract}
    \noindent We present a scheme called the \textit{reduced parameterization} which allows us to parameterize and construct new explicit limit shapes of loz\-enge tilings. Using this scheme together with the tangent plane method, we obtain a limit shape which contains two cusps in a single frozen facet, and a family of limit shapes on doubly connected domains. This family consists of $A\times B\times A$-hexagons with $C\times D\times C$-hexagonal holes located on a diagonal. As $D\to0$, the hexagonal hole approaches a rhombic hole, which is solved as a degenerate case.
\end{abstract}

%\noindent\textbf{Keywords.} Limit shape, Lozenge tiling, Doubly connected, Elliptic functions.

\section{Introduction}
The tangent plane method has been used successfully to construct many different types of limit shapes since its introduction in \cite{KenyonPrauseGradientvariational}. The main difficulty is that the critical points of the functions $s, t, c$ need to align \cite{KenyonPrauseHarmonicity}. This problem has become more prominent recently, as the tangent plane method has been extended to multiply connected domains \cite{KuchumovHarmonic}. In these situations, the parameterization becomes quite complicated, making the problem of aligning critical points a considerable undertaking.

In this article, we present a scheme which we call the \textit{reduced parameterization}. This scheme circumvents the problem of aligning critical points in the tangent plane method, which is mentioned in \cite[Subsection 6.2]{KenyonPrauseGradientvariational} and \cite[Lemma 2.1]{KenyonPrauseHarmonicity}. The reduced parameterization produces a system of simultaneous equations directly related to the boundary of the domain, which, when satisfied, implies that the critical points align. This system is solved numerically. With this improvement, the tangent plane method can be applied to more complicated domains than previously feasible. In particular, we construct a limit shape which contains a frozen facet with two cusps, and several limit shapes of hexagonal domains with a hole.

There are many approaches to examine the behaviour of tilings and their limit shapes. A combinatorial approach was used successfully in \cite{JockuschProppShorArcticCircleTheorem}\footnote{The original preprint was uploaded to arXiv in 1998, see \url{https://arxiv.org/abs/math/9801068}. An updated version was published in a peer-reviewed journal in 2026.} to prove the Arctic circle theorem, leading to a significant development in the study of limit shape phenomena. Following this, lozenge tilings of hexagons were examined in \cite{CohnLarsenProppPlanepartition}, and a variational principle for dimers was established in \cite{CohnKenyonProppVariationalPrinciple}. In this article, we focus on this variational approach. For comprehensive theory on tilings and limit shapes, see \cite{KenyonLecturesOnDimers} for dimers and \cite{GorinLecturesLozengeBook} for lozenges.

The variational principle for dimers is formulated as follows. Consider the gradient variational problem for a \textit{height function} $h:\Omega\to\mathbb{R}$, $\Omega\subset\mathbb{R}^2$, where the quantity to be minimized is given by
\begin{equation}\label{eq:VariationalProblem}
    \int_\Omega \sigma(\nabla h(x, y))\,\mathrm{d}x\,\mathrm{d}y, \quad h|_{\partial\Omega}=h_0.
\end{equation}
Here, $\sigma:\mathcal{N}\to\mathbb{R}$ denotes a smooth and strictly convex function in $\mathrm{int}(\mathcal{N})$ called the \textit{surface tension}, and $\mathcal{N}\subset\mathbb{R}^2$ denotes a closed, convex \textit{Newton polygon}. The height function $h$ is a locally Lipschitz continuous extension of the Dirichlet boundary conditions $h|_{\partial\Omega}=h_0$ with $\nabla h\in\mathcal{N}$ almost everywhere. Finding the minimizing height function of variational problem (\ref{eq:VariationalProblem}) is equivalent to finding the limit shape of $\Omega$. A complete classification of dimer model limit shapes is presented in \cite{ADPZdimermodels}. It is shown that in the dimer model, every arctic curve with suitable boundary conditions is algebraic. Furthermore, a proof of minimality is provided, which applies to the limit shapes of this article. 

Besides the variational approach, limit shapes can be studied with methods from integrable probability \cite{GorinLecturesLozengeBook}. These methods give detailed information, but the required asymptotic analysis is highly dependent on $\Omega$. The \textit{tangent method}, introduced in \cite{ColomoSportielloTangentMethod1} and expanded upon in \cite{DiFrancescoGuitterTangentMethod2}, provides a simpler procedure. This method requires only the asymptotics of a boundary one-point function, and constructs the arctic curve as an envelope of tangent lines.

In \cite{KenyonPrauseGradientvariational}, it is shown that variational problem (\ref{eq:VariationalProblem}) is equivalent to a certain harmonic extension problem. The resulting method is called the \textit{tangent plane method}, and it constructs the entire limit shape as an envelope of tangent planes in $\mathbb{R}^3$. In \cite{KenyonPrauseGradientvariational} and \cite{KenyonPrauseHarmonicity}, this method is applied to several models, such as the dimer model and the five-vertex model. The tangent plane method does not require any asymptotic analysis specific to the domain, but does require that the surface tension of the model is explicitly known.

The variational principle is extended to domino tilings of multiply connected domains in \cite{KuchumovVariationalPrinciple}, and in \cite{KuchumovHarmonic} the tangent plane method is extended to multiply connected domains, specifically the Aztec diamond with a hole. Multiply connected domains have been examined several times in different settings, see for example \cite{BorodinGorinGuionnetGaussianAsymptotics,BorotGorinGuionneteMacroscopicAsymptotics,BufetovGorinFourierTransform,KenyonOkounkovBurgersEq}. Especially interesting is the lozenge hexagon with a rhombic hole (also known as a \textit{holey hexagon}) because it can be treated as two trapezoidal domains glued together. It is one of the simplest examples of a multiply connected domain for lozenge tilings, akin to the Aztec diamond with a hole for domino tilings. In addition to rhombic holes, we also examine hexagonal holes in this article.

Section \ref{sec:TangentPlaneMethod} contains an overview of the theory of the tangent plane method. In Section \ref{sec:ReducedParam}, the reduced parameterization is introduced for simply connected domains, which is expanded to doubly connected domains in Section \ref{sec:DoublyConnectReg} using elliptic functions. Sections \ref{sec:Examples} and \ref{sec:ChangePositionHoles} contain examples of doubly connected limit shapes. Finally, minimality results are discussed in Section \ref{sec:Minimality}.

\vspace{12pt}
\noindent\textbf{AI statement.} The author has used Claude Opus 5.5 and Claude Sonnet 5.5 by Anthropic and ChatGPT 5.5 by OpenAI as research assistants when writing and finalizing this work, but \textit{not} when developing the main results. This includes using AI to understand the content of articles, discuss proof methods, and find references. ChatGPT 5.5 generated the original proof of Proposition \ref{prop:reflectionTransform}, which was manually verified and reformulated. AI has not generated any text or figures present in this work. The author assumes full responsibility for the content of this work.

%\renewcommand{\abstractname}{AI statement}
%\begin{abstract}
    %The author has used Claude Sonnet 5.5 by Anthropic and ChatGPT 5.5 by OpenAI as research assistants when writing and finalizing this work, but \textit{not} when developing the main results. This includes using AI to understand the content of articles, discuss proof methods, and find references. ChatGPT 5.5 generated the original proof of Proposition \ref{prop:reflectionTransform}, which was manually verified and reformulated. AI has not generated any text or figures present in this work. The author assumes full responsibility for the content of this work.
%\end{abstract}

\section{The tangent plane method}\label{sec:TangentPlaneMethod}

The content of this section is presented in detail in \cite{KenyonPrauseGradientvariational}. See also \cite{KenyonPrauseHarmonicity} for further explanation and examples.

\subsection{Preliminary information}

The liquid region $\mathcal{L}$ is the subset of $\Omega$ where the gradient map $\nabla h:\Omega\to\mathcal{N}$ maps to $\mathrm{int}(\mathcal{N})$. In other words, it is the subset where random fluctuations occur and every type of lozenge is locally present. The boundary $\partial\mathcal{L}$ is called the \textit{arctic curve}, and the remaining regions of $\Omega\setminus\mathcal{L}$, where only one type of lozenge is present\footnote{There are no gaseous regions in this article.}, are called \textit{frozen regions}. The Newton polygon $\mathcal{N}$ is the set of slopes that the height function can attain. If $(x, y)\in\Omega$ is located in a frozen region, then the slope is maximal and $\nabla h(x, y)=(s, t)$ lies in a corner of $\mathcal{N}$. The amoeba $\mathcal{A}$ is the closure of set $\nabla\sigma(\mathrm{int}(\mathcal{N}))$. In fact, the gradient $\nabla\sigma$ is a one-to-one map between $\mathrm{int}(\mathcal{N})$ and $\mathrm{int}(\mathcal{A})$. The boundary $\partial\mathcal{A}$ consists of several disconnected curves, that each correspond to a corner of $\mathcal{N}$.

Let $z=u(s, t)+i\,v(s, t)$ denote the conformal coordinate system of the Riemannian metric induced on $\mathrm{int}(\mathcal{N})$ through the Hessian matrix of $\sigma$. We call $z$ the \textit{intrinsic coordinate}. The quantity 
\begin{equation}\label{eq:ComplexSlope}
    \gamma=\frac{s_z}{t_z}
\end{equation}
is called the \textit{complex slope}. On the arctic curve $\partial\mathcal{L}$, the complex slope is real-valued and equal to the slope of the corresponding tangent line. Inside $\mathcal{L}$, the complex slope is generally complex-valued. Using Equation (\ref{eq:ComplexSlope}), we can treat $s, t$ (and $\gamma$) as functions of the intrinsic coordinate $z$. 

Inside the liquid region $\mathcal{L}$, minimizers of variational problem (\ref{eq:VariationalProblem}) solve the associated Euler-Lagrange equation
\begin{equation}
    \mathrm{div}(\nabla\sigma(\nabla h))=0.
\end{equation}
There is also a canonical mapping from the liquid region $\mathcal{L}$ to the amoeba $\mathcal{A}$ through $(x, y)\mapsto\nabla\sigma(\nabla h(x, y))$. By composing with $z$, we obtain an intrinsic complex structure on $\mathcal{L}$.

For the lozenge tilings in this article, we choose a specific projection of the domain $\Omega$ consisting of vertical, horizontal, and diagonal line segments. The characteristic polynomial obtained from the corresponding fundamental domain is $P(z, w)=-1+z+w$. From this we extract the Newton polygon $\mathcal{N}=\mathrm{cvx}\{(0, 0), (0, 1), (1, 0)\}$. This choice of projection is made because it makes some calculations easier, but any reasonable Newton polygon is usable\footnote{The Newton polygon $\mathcal{N}=\mathrm{cvx}\{(0, -\sqrt{2}), (\sqrt{3/2}, 1/\sqrt{2}), (-\sqrt{3/2}, 1/\sqrt{2})\}$ corresponds to the natural isometric projection of the domain $\Omega$, where lozenges are rhombi with a 60 degree angle. This projection is used in simulations in this article.}. Once the correct conformal structure has been found in one projection, it is simple to transfer it to any other Newton polygon.

The complex slope $\gamma$ is related to $z$ and $w$ by M\"{o}bius transforms. For our choice of projection we have
\begin{equation}\label{eq:zgammaMobius}
    z(\gamma)=\frac{\gamma}{1+\gamma},\quad w(\gamma)=\frac{1}{1+\gamma},
\end{equation}
which clearly satisfy the spectral curve equation $P(z, w)=-1+z+w=0$. By inverting these transforms, we obtain $\gamma$ as a function of $z$, which will be useful in later sections.

\subsection{Harmonic parameterization}\label{subsec:harmonicPara}

For every point $(x, y)\in\mathcal{L}$, there is a corresponding height value $h(x, y)$ given by the height function that minimizes variational problem (\ref{eq:VariationalProblem}). The ordered triple $(x, y, h(x, y))$ creates a surface in $\mathbb{R}^3$, with the slope given by $\nabla h(x, y)=(s, t)\in\mathrm{int}(\mathcal{N})$. Now, consider the plane $P$ that is tangent to the surface at the point $(x, y, h(x, y))$. It intercepts the vertical axis at $h(x, y)-(sx+ty)$. Consequently, we define the \textit{intercept function} $c(x, y)\mathrel{\mathop:}=h(x, y)-(sx+ty)$ such that $P=\{x_3=sx+ty+c\}$ in the coordinates $(x, y, x_3)\in\mathbb{R}^3$. The following theorem allows us to view $c$ as a function of the intrinsic coordinate $z$.
\begin{theorem}[Theorem 3.1 in \cite{KenyonPrauseGradientvariational}]\label{thm:stcHarmonic}
    The functions $s$, $t$, and $c=h-(sx+ty)$ are all harmonic in the liquid region $\mathcal{L}$ with respect to the intrinsic coordinate $z$.
\end{theorem}
Because the map $(x, y)\mapsto z$ is generally many-to-one, $c$ is multivalued when viewed as a function of $z$ using Theorem \ref{thm:stcHarmonic}. The triple $(x, y, h)$ corresponds to a well-defined surface in $\mathbb{R}^3$ and $h$ should therefore be single-valued. We address this discrepancy in Subsection \ref{subsec:coveringmaps}.

Consider a point in $\mathcal{L}$ that is approaching the arctic curve $\partial\mathcal{L}$. Beyond $\partial\mathcal{L}$ there is a frozen region with only one type of tile present, which corresponds to a plane $P_0=\{x_3=s_0x+t_0y+c_0\}$. Since $s, t, c$ are harmonic in $\mathcal{L}$ and therefore continuous, they must have constant boundary conditions $s=s_0$, $t=t_0$, and $c=c_0$ along the boundary of this frozen region. At the points of $\partial\mathcal{L}$ where there is a shift of frozen regions, there is a corresponding shift of boundary conditions. In other words, $s, t, c$ have piecewise constant boundary conditions.

The fact that for every $(x, y)\in\mathcal{L}$ there is a plane $P=\{x_3=sx+ty+c\}$ that is tangent to the minimizer $h$, together with Theorem \ref{thm:stcHarmonic}, implies in the following theorem.

\begin{theorem}[Theorem 3.2 in \cite{KenyonPrauseGradientvariational}]
    The minimizer of variational problem \textnormal{(\ref{eq:VariationalProblem})} is an envelope of harmonically moving planes in $\mathbb{R}^3$.
\end{theorem}

We describe these harmonically moving planes using the important \textit{tangent plane equation}
\begin{equation}\label{eq:TangentPlane}
    h=sx+ty+c.
\end{equation}
Taking the $z$-derivative of $h$ gives us
\begin{align*}
    h_z&=h_x x_z+h_y y_z\\
    &=s x_z+t y_z\\
    &= (s x + t y)_z-s_z x-t_z y,
\end{align*}
which can be rewritten as
\[s_z x + t_z y + (h-(sx+ty))_z=0.\]
Using $c=h-(sx+ty)$, we get the equally important equation
\begin{equation}\label{eq:TangentLine}
    s_z x+ t_z y+ c_z=0,
\end{equation}
which is called the \textit{tangent line equation}. The tangent line equation describes the envelope of lines in $\mathbb{R}^2$ that are tangent to $\partial\mathcal{L}\subset\mathbb{R}^2$.

Finally, since $\mathrm{Im}(\gamma)<0$, we can use the tangent line equation to express $x$ and $y$ in terms of $z$. By dividing by $t_z$ and $s_z$ respectively and then taking the imaginary part of the equation, we find that
\begin{equation}\label{eq:xycoords}
    x(z)=-\frac{\mathrm{Im}(c_z/t_z)}{\mathrm{Im}(\gamma)},\quad y(z)=-\frac{\mathrm{Im}(c_z/s_z)}{\mathrm{Im}(1/\gamma)}.
\end{equation}
With these formulas, we can express $h$ as a function of $z$ using the tangent plane equation. To find the limit shape, we plot the triple $(x, y, h)$ as a function of $z$ over a uniformizing domain.

\subsection{Covering maps}\label{subsec:coveringmaps}

Consider two distinct points $(x_1, y_1), (x_2, y_2)\in\Omega$ that have the same slope $\nabla h(x_1, y_1)=(s, t)=\nabla h(x_2, y_2)$. These points can correspond to two different planes, and thus two different intercept values $c(x_1, y_1)\neq c(x_2, y_2)$. In other words, the intercept function $c$ is dependent on the position $(x, y)$ and not the slope $(s, t)$. In constrast, the intrinsic coordinate $z$ is by definition only dependent on the slope $(s, t)$, so $z$ cannot distinguish between the points $(x_1, y_1)$ and $(x_2, y_2)$. Thus, the map $(x, y)\mapsto z$ is many-to-one.

Consider $c=h-(sx+ty)$ viewed through Theorem \ref{thm:stcHarmonic}. For the case of (non-trivial) lozenge tilings, there are always at least two frozen regions with the same slope. Consequently, $c(z)$ can attain at least two values at a given point, which would result in the surface given by $(x(z), y(z), h(z))$ having erroneous layers or self-intersections. To rectify this, we introduce a cover of $z$ which parameterizes $\mathcal{L}$. The degree of the cover is dependent on how many times a particular planar slope is achieved, which in turn depends on the domain $\Omega$. We let $u$ denote the \textit{uniformizing coordinate} and let $z(u)$ denote the covering map. For example, $z(u)$ is a rational map if the uniformizing domain is the upper half plane $\mathbb{H}$. From Section \ref{sec:DoublyConnectReg} onwards, we choose an annulus in $\mathbb{C}$ to be the uniformizing domain, and in turn, $z(u)$ is an elliptic function.

To be able to plot the limit shape, we need to find the correct covering map $z(u)$. This cover depends on the conformal structure of $\mathcal{L}$, which we do not have prior access to. It turns out to be easier to find the complex slope $\gamma(u)$, and once $\gamma(u)$ is found we can use the M\"{o}bius transform (\ref{eq:zgammaMobius}) to find $z(u)$. In practice, $\gamma(u)$ and $z(u)$ encode the same information, so finding the explicit formula for $z(u)$ is usually unnecessary. See Section \ref{sec:ReducedParam} for more details.

Finally, with the correct covering map found, the map $(x, y)\mapsto u$ is one-to-one. Thus $c(z(u))$ and $h(z(u))$ both become single-valued functions in terms of $u$, which we write as $c(u)$ and $h(u)$ to keep the notation compact. Similarly, we write $x(u), y(u), s(u)$ and $t(u)$.

\subsection{Formulaic approach}\label{subsec:FormulaicApproach}

Here we present the tangent plane method in its entirety. Assume that we are given a boundary $\Omega$ and a Newton polygon $\mathcal{N}$. The limit shape can be found by following these steps: 

\begin{enumerate}
    \item Make an educated guess of the planes $P_j$ that touch the liquid region $\mathcal{L}$. This guess is usually based on simulations or intuition.
    \item Calculate the plane equation $P_j=\{x_3=s_jx+t_jy+c_j\}$ for every such plane and extract the boundary values that $s, t, c$ should have. Use any preferred method to find the location of the discontinuity points around the boundary, and then harmonically extend $s, t, c$ to the uniformizing domain.
    \item Plot $(x, y, h)$ over the uniformizing domain and verify that the resulting surface behaves as expected. %i.e. correct boundary conditions, no layers or self-intersection.
    \item Prove that the height function $h$ is the minimizer of variational problem (\ref{eq:VariationalProblem}). For dimer models, \cite{ADPZdimermodels} provides a general method which is used in Section \ref{sec:Minimality}.
\end{enumerate}
The second step is generally the cumbersome part. The parameters which correspond to the discontinuity points are uniquely\footnote{Unique up to a conformal automorphism on the uniformizing domain.} determined by the conformal structure of $\mathcal{L}$. The standard way to find these parameters is to utilize the following lemma.
\begin{lemma}[Lemma 2.1 in \cite{KenyonPrauseHarmonicity}]
    The quantity $c_u$ vanishes at the critical points of $z(u)$. At higher order critical points $c_u$ vanishes with the corresponding higher multiplicity.
\end{lemma}

As a corollary, every zero of $s_u$ and $t_u$ must also be a zero of $c_u$ for the surface to be well-defined. One simply has to align these zeros. Unfortunately, it is very difficult to align them in a general setting, because the number of parameters depends on the number of frozen regions, ergo on the domain $\Omega$. As a result, when considering intricate boundaries, the equations rapidly increase in complexity beyond practicality. To examine more interesting domains, we need a systematic procedure that finds these parameters.

\section{The reduced parameterization}\label{sec:ReducedParam}

When the expected liquid region $\mathcal{L}$ is simply connected, we choose the upper half plane $\mathbb{H}$ as our uniformizing domain. One way to harmonically extend $s, t, c$ from $\mathbb{R}$ to $\mathbb{H}$ is to combine translated copies of the argument function $\arg(z)$. Using $\arg(z)=\mathrm{Im}(\log(z))$, the Wirtinger derivatives of these harmonic extensions are rational functions which solve the tangent line equation
\[s_u x+t_u y+c_u=0.\]

It is demonstrated in \cite{ADPZdimermodels} and \cite{KenyonOkounkovBurgersEq} that rational functions can be used to parameterize the arctic curve $\partial\mathcal{L}$, and in turn, the entire limit shape. In that context, polynomials of the form $\prod_j(u-a_j)$ play a central role, since the rational parameterization is created using quotients of them. This construction suggests that it is possible to circumvent the alignment of critical points. The aim of this section is to adapt this approach to the tangent plane method, which we call the \textit{reduced parameterization}. For the origin of this idea, see \cite{KenyonAnalyticparam}.

Let $\{a_j\}$ denote the parameters which correspond to the discontinuity points mentioned in Subsection \ref{subsec:FormulaicApproach}. We may multiply $s_u, t_u, c_u$ by the factor $u-a_j$ without affecting the solution set $\{(x, y): s_u x+t_u y+c_u=0\}$ of the tangent line equation. By carrying out this multiplication for every $a_j$ that exists in a denominator of $s_u, t_u, c_u$, we can reduce them to the polynomials
\begin{align}
    A(u)&=K_A\prod_j(u-A_j),\\
    B(u)&=K_B\prod_j(u-B_j),\\
    C(u)&=K_C\prod_j(u-C_j),
\end{align}
respectively, where $K_A, K_B, K_C\in\mathbb{R}$ and $A_j, B_j, C_j\in\mathbb{R}$, $j\in\{1, \ldots, n\}$. They solve the \textit{reduced tangent line equation}
\begin{equation}
    A(u)x+B(u)y+C(u)=0,
\end{equation}
which has the same solutions as the original tangent line equation. This reduction from $s(u), t(u), c(u)$ to $A(u), B(u), C(u)$ is the essence of the reduced parameterization. As we will see, it is more convenient to work with the reduced counterparts than the original $s, t, c$.

If $s_u=0$ for some $u$, then the tangent line equation degenerates to $y=-\frac{c_u}{t_u}$; a horizontal tangent line. In a similar fashion, zeros of $t_u$ correspond to vertical tangents and zeros of $c_u$ correspond to tangent lines through the origin. The same property holds for the reduced tangent line equation: zeros of $A(u)$ correspond to horizontal tangents, zeros of $B(u)$ correspond to vertical tangents and zeros of $C(u)$ correspond to tangent lines through the origin.

Using the reduced parameterization, we gain a new expression for the complex slope $\gamma$ through $\gamma=\frac{s_u}{t_u}=\frac{A(u)}{B(u)}$. The identity \cite{KOSdimersAmoebae} (see also \cite{KuchumovHarmonic})
\begin{equation}
    (s, t)=\Big(\frac{1}{\pi}\arg(w), -\frac{1}{\pi}\arg(z)\Big)
\end{equation}
and the M\"{o}bius transform relationship of Equation (\ref{eq:zgammaMobius}) gives us the formulas
\begin{align}
    s(\gamma)&=\frac{1}{\pi}\arg\Big(\frac{1}{1+\gamma}\Big),\label{eq:gammasDependancy}\\
    t(\gamma)&=-\frac{1}{\pi}\arg\Big(\frac{\gamma}{1+\gamma}\Big).\label{eq:gammatDependancy}
\end{align}
Differentiation with respect to $\gamma$ yields
\begin{align*}
    s_\gamma&=\frac{i}{2\pi}\frac{1}{1+\gamma}=\frac{i}{2\pi}\frac{B(u)}{A(u)+B(u)},\\
    t_\gamma&=\frac{i}{2\pi}\frac{1}{\gamma(1+\gamma)}=\frac{i}{2\pi}\frac{B(u)}{A(u)}\frac{B(u)}{A(u)+B(u)}.
\end{align*}
From logarithmic differentiation of $\gamma=\frac{A(u)}{B(u)}$ we get
\begin{align*}
    \gamma_u&=\gamma\Big(\sum_j\frac{1}{u-A_j}-\sum_j\frac{1}{u-B_j}\Big)\\
    &=\frac{A(u)}{B(u)}\Big(\sum_j\frac{1}{u-A_j}-\sum_j\frac{1}{u-B_j}\Big).
\end{align*}
Now we can reconstruct $s_u$ and $t_u$ from $A(u)$ and $B(u)$, obtaining
\begin{align}
    s_u&=s_\gamma \gamma_u=\frac{i}{2\pi}\frac{A(u)}{A(u)+B(u)}\Big(\sum_j\frac{1}{u-A_j}-\sum_j\frac{1}{u-B_j}\Big),\\
    t_u&=t_\gamma \gamma_u=\frac{i}{2\pi}\frac{B(u)}{A(u)+B(u)}\Big(\sum_j\frac{1}{u-A_j}-\sum_j\frac{1}{u-B_j}\Big).
\end{align}
By direct comparison, we also see that
\begin{equation}
    c_u=\frac{i}{2\pi}\frac{C(u)}{A(u)+B(u)}\Big(\sum_j\frac{1}{u-A_j}-\sum_j\frac{1}{u-B_j}\Big).
\end{equation}
Notice that the parentheses in $s_u, t_u, c_u$ have some zeros which, of course, are shared by $s_u, t_u, c_u$. In this way, we guarantee that the required zeros are aligned and rectify the primary problem of the original parameterization.

By examining the reduced tangent line equation one sees that the constants $K_A, K_B, K_C$ are scaling factors of the limit shape. If $K_A$ is doubled, the resulting limit shape is squeezed to half its original size in the $x$-direction and vice versa; similarly for $K_B$ and the $y$-direction. The constant $K_C$ scales the entire limit shape: If $K_C$ is doubled, the limit shape doubles in size. Furthermore, we can multiply the reduced tangent line equation by any constant without changing the solution set. In other words, we are only interested in the ratios between $K_A, K_B,$ and $K_C$. Without loss of generality, we set $K_A=1$. The points where $\gamma=-1$ correspond to diagonal tangent lines (parallel to the line $y=x$). The constant $K_B$ is found by examining one such point. Suppose $u_0$ satisfies $\gamma(u_0)=-1$. Then $\frac{A(u_0)}{B(u_0)}=-1$, which implies that $u_0$ is not a zero of $A(u)$ and $B(u)$. Consequently, we get the expression
\begin{equation}\label{eq:K_Bformula}
    K_B=-\frac{\prod_j(u_0-A_j)}{\prod_j(u_0-B_j)}.
\end{equation}

The constant $K_C$ can be found by examining a specific residue. From the boundary conditions of $c$ we gain knowledge of the residues of $c_u$, as they are equal to $\frac{i}{2\pi}$ times the jump sizes of $c$ at discontinuity points. We have to be careful since every such discontinuity point is not suitable for the following calculation. Suppose $A_k\in\{A_j\}$ (or $\{B_j\}$, analogue calculation) is such a discontinuity point with jump size $J(A_k)$, and assume further that $C(A_k)\neq0$. Then
\begin{align*}
    \frac{i}{2\pi}J(A_k)&=\mathrm{Res}(c_u, A_k)\\
    &=\lim_{u\to A_k}(u-A_k)\frac{i}{2\pi}\frac{C(u)}{A(u)+B(u)}\Big(\sum_j \frac{1}{u-A_j}-\sum_j\frac{1}{u-B_j}\Big)\\
    &=\frac{i}{2\pi}\frac{C(A_k)}{B(A_k)},
\end{align*}
from which we find that
\begin{equation}\label{eq:K_Cformula}
    K_C=J(A_k)\frac{B(A_k)}{\prod_j(A_k-C_j)}.
\end{equation}
It is important that $C(A_k)\neq0$; otherwise the residue would be equal to 0 and we would gain no information. Fortunately, there is always an $A_k$ available for this residue calculation, since every horizontal tangent line cannot pass through the origin.

Now we just need to find the parameters $A_j, B_j, C_j$. Since they are dependent on the boundary data, the details vary from case to case. However, there is a general procedure that finds the parameters, which we illustrate with an example.

\subsection{Double cusp example}\label{subsec:DoubleCuspExample}

When considering limit shapes of non-convex domains, cusps usually appear in the arctic curve. These cusps are often located precisely where a shift of facets occurs in the frozen region (see e.g. \cite{KenyonLecturesOnDimers,KenyonOkounkovBurgersEq, KenyonPrauseGradientvariational, KenyonPrauseHarmonicity}), letting us apply \cite{ADPZdimermodels} to prove minimality. The situation becomes more complicated when considering multiple cusps in a single facet. When two cusps are present, we say that the facet has a \textit{double cusp}. To the best of the author's knowledge, there is no explicit example of a limit shape with a double cusp present in the literature, although they are investigated in \cite{ADPZdimermodels} and \cite{HuangHeightFluctuations}. In fact, even triple cusps should be possible according to \cite{HuangHeightFluctuations}.

\begin{figure}[tb]
    \centering
    \includegraphics[scale=0.07]{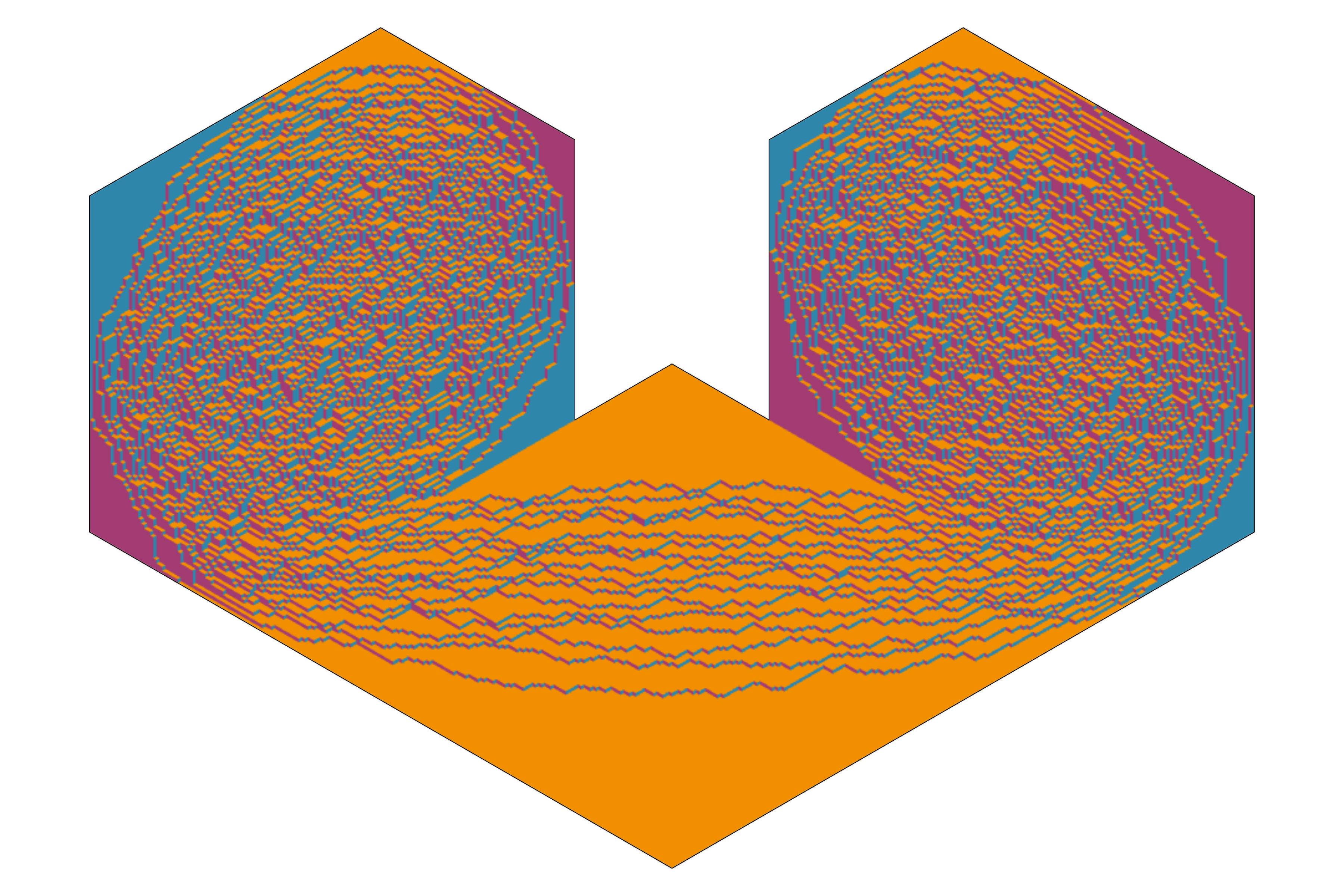}
    \caption{A uniform lozenge tiling which seems to exhibit a double cusp in the middle facet (orange). Created using Leonid Petrov's simulation tools \cite{PetrovUltimateLoz}.}
    \label{fig:DoubleCuspSimulation}
\end{figure}

Figure \ref{fig:DoubleCuspSimulation} shows a simulation of a uniform lozenge tiling which seems to contain a double cusp. The boundary of this simulation is, in some sense, the simplest possible candidate for lozenge tilings that could contain a double cusp. We can construct the corresponding limit shape using the tangent plane method accompanied by the reduced parameterization\footnote{The reduced parameterization is not strictly necessary, but the author was unable to find the correct parameters $\{a_j\}$ without utilizing the reduced parameterization.}. For a proof of minimality, see Subsection \ref{subsec:ProofDoubleCusp}.

\begin{figure}
    \centering
    \begin{tikzpicture}[scale=3.5]
        %hexagon
        \draw (0,0)--(1,0)--(3/2,1/2)--(3/2,1)--(7/6,1)--(9/12,7/12)--(9/12,9/12)--(7/12,9/12)--(1,7/6)--(1,3/2)--(1/2,3/2)--(0,1)--(0,0);
        %coordinates
        \draw (0,0) node[anchor=north] {$(0, 0, 0)$};
        \draw (1,0) node[anchor=north] {$(1, 0, 0)$};
        \draw (3/2,1/2) node[anchor=west] {$(\frac{3}{2}, \frac{1}{2}, \frac{1}{2})$};
        \draw (3/2,1) node[anchor=west] {$(\frac{3}{2}, 1, \frac{1}{2})$};
        \draw (7/6+0.20,1+0.05) node[rotate=30,anchor=south] {$(\frac{7}{6}, 1, \frac{1}{2})$};
        \draw (9/12,7/12) node[anchor=north] {$(\frac{9}{12}, \frac{7}{12}, \frac{1}{12})$};
        \draw (9/12+0.2,9/12+0.08) node[rotate=30,anchor=south] {$(\frac{9}{12}, \frac{9}{12}, \frac{1}{12})$};
        \draw (7/12,9/12) node[anchor=east] {$(\frac{7}{12}, \frac{9}{12}, \frac{1}{12})$};
        \draw (1,7/6+0.02) node[rotate=30,anchor=west] {$(1, \frac{7}{6}, \frac{1}{2})$};
        \draw (1,3/2) node[anchor=south] {$(1, \frac{3}{2}, \frac{1}{2})$};
        \draw (1/2,3/2) node[anchor=south] {$(\frac{1}{2}, \frac{3}{2}, \frac{1}{2})$};
        \draw (0,1) node[anchor=east] {$(0, 1, 0)$};
        %arrow
        %\draw [->] (0,0)--(0.1,0.1);
        %z
        %\draw[color=blue] (0.5,-0.3) node[anchor=north] {$z=1/\sqrt{3}$};
        %parameters
        \draw[color=blue] (0,1/2) node[anchor=west] {$a_{12}$};
        \draw[color=blue] (1/4+0.06,5/4-0.06) node {$a_{11}$};
        \draw[color=blue] (3/4,6/4) node[anchor=north] {$a_{10}$};
        \draw[color=blue] (1,5/4+0.05) node[anchor=east] {$a_{9}$};
        \draw[color=blue] (3/4,1-0.05) node[anchor=south] {$a_{8}$};
        \draw[color=blue] (2/3-0.06,3/4+0.01) node[anchor=north] {$a_{7}$};
        \draw[color=blue] (3/4+0.02,2/3-0.06) node[anchor=east] {$a_{6}$};
        \draw[color=blue] (1,3/4+0.05) node[anchor=north] {$a_{5}$};
        \draw[color=blue] (5/4+0.05,1) node[anchor=north] {$a_{4}$};
        \draw[color=blue] (6/4,3/4) node[anchor=east] {$a_{3}$};
        \draw[color=blue] (5/4-0.06,1/4+0.06) node {$a_{2}$};
        \draw[color=blue] (1/2,0) node[anchor=south] {$a_{1}$};
        %omega
        \draw (9/24,9/24) node {$\Omega$};
    \end{tikzpicture}
    \caption{The domain $\Omega$ of the example. The points $\{a_j\}$ where there is a shift of facets are marked in blue. Note the difference in projection compared to Figure \ref{fig:DoubleCuspSimulation}.}
    \label{fig:DoubleCuspBoundarySetup}
\end{figure}
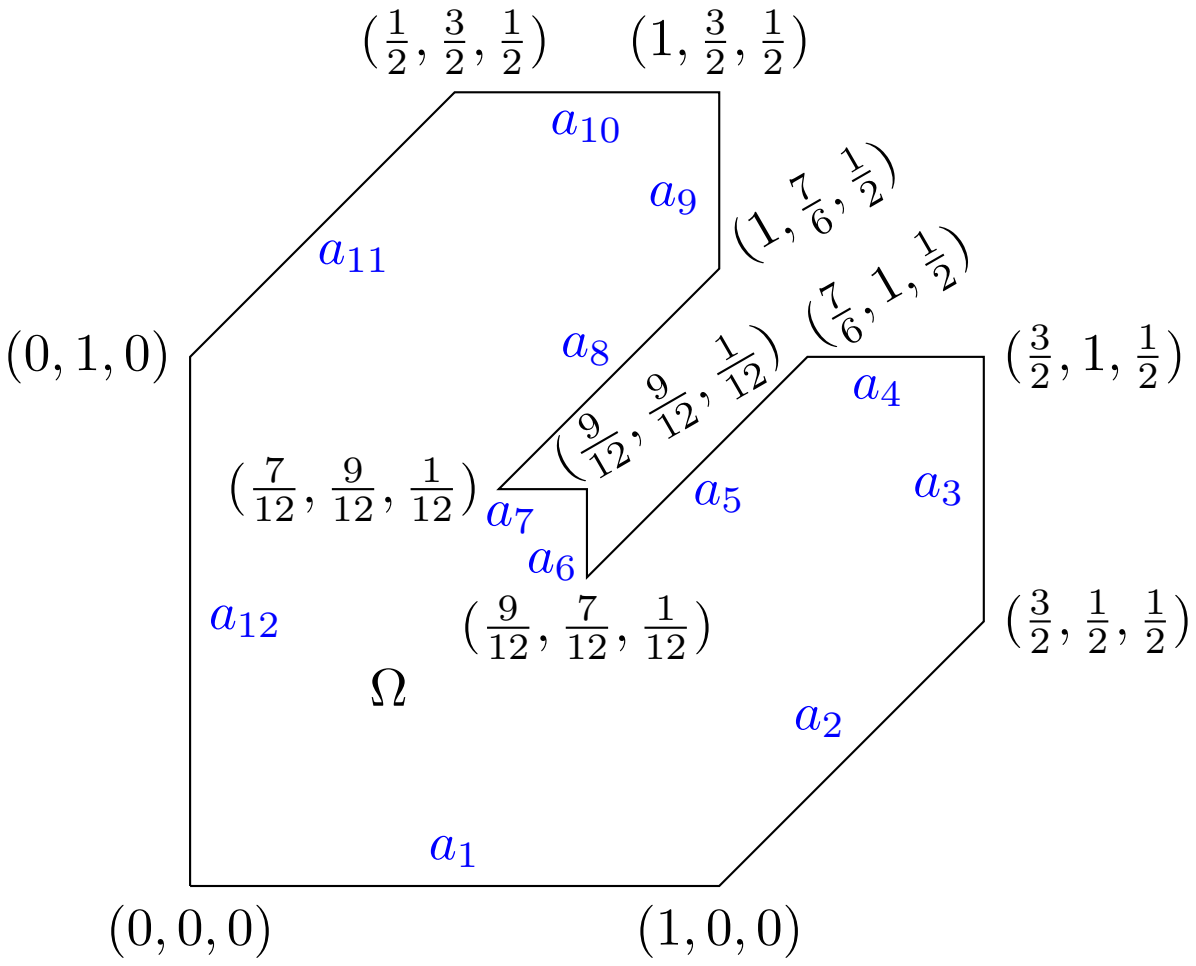

Consider the domain $\Omega$ in Figure \ref{fig:DoubleCuspBoundarySetup}. Since the expected liqud region $\mathcal{L}$ is simply connected, we choose the upper half plane $\mathbb{H}$ as our uniformizing domain. There are 12 frozen regions in the simulation in Figure \ref{fig:DoubleCuspSimulation}, so we need 12 parameters $a_{j}\in\mathbb{R}\cup\{\infty\}$, $j\in\{1, \ldots, 12\}$, to parameterize $\mathcal{L}$. By symmetry along the diagonal, we see that $a_j=-a_{13-j}$. Starting from $(0, 0, 0)$ anticlockwise, we traverse around the expected arctic curve $\partial\mathcal{L}$ and tabulate every frozen plane touching $\partial\mathcal{L}$. This produces the \textit{boundary condition table} given by Table \ref{tab:BoundaryConds}.

\begin{table}[tb]
    \centering
    \resizebox{\textwidth}{!}{
    \begin{tabular}{cccccccc}
        \toprule
        $u$ & $(-\infty, a_{1})$ & $(a_{1}, a_{2})$ & $(a_{2}, a_{3})$ & $(a_{3}, a_{4})$ & $(a_{4}, a_{5})$ & $(a_{5}, a_{6})$ & $(a_{6}, a_{7})$\\
        \midrule
        $s$ & $0$ & $0$ & $1$ & $0$ & $0$ & $1$ & $0$\\
        $t$ & $0$ & $1$ & $0$ & $0$ & $1$ & $0$ & $0$\\
        $c$ & $0$ & $0$ & $-1$ & $\frac{1}{2}$ & $-\frac{1}{2}$ & $-\frac{2}{3}$ & $\frac{1}{12}$\\
        \midrule
        $u$ & $(a_{7}, a_{8})$ & $(a_{8}, a_{9})$ & $(a_{9}, a_{10})$ &
        $(a_{10}, a_{11})$ & $(a_{11}, a_{12})$ & $(a_{12}, \infty)$ &\\
        \midrule
        $s$ & $0$ & $1$ & $0$ & $0$ & $1$ & $0$ &\\
        $t$ & $1$ & $0$ & $0$ & $1$ & $0$ & $0$ &\\
        $c$ & $-\frac{2}{3}$ & $-\frac{1}{2}$ & $\frac{1}{2}$ & $-1$ & $0$ & $0$ &\\
        \bottomrule
    \end{tabular}
    }
    \caption{Boundary condition table corresponding to Figure \ref{fig:DoubleCuspBoundarySetup}.}
    \label{tab:BoundaryConds}
\end{table}

To parameterize the limit shape, we require a cover of degree $4$. We let $u\in\mathbb{H}$ denote the uniformizing coordinate and let $z(u)$ be a rational function of degree $4$. Consequently, the functions $A(u), B(u), C(u)$ are polynomials of degree 4, and the complex slope $\gamma(u)$ is a rational function of degree 4.

Now we need to find parameters $A_j, B_j, C_j$ using the boundary data. Let $D_j$ denote the diagonal tangency points of $\partial\mathcal{L}$. Starting from $a_1$, we set $a_1=A_1$, $a_2=D_1$, $a_3=B_1$, and so on until $a_{12}=B_4$. The symmetry condition $a_j=-a_{13-j}$ implies that
\begin{align*}
    A_1&=-B_4,\quad\quad B_1=-A_4,\quad\quad D_1=-D_4,\\
    A_2&=-B_3,\quad\quad B_2=-A_3,\quad\quad D_2=-D_3.
\end{align*}
To calculate $K_B$ and $K_C$, we choose $u_0=D_1$ and $A_k=A_4$ with $J(A_k)=-3/2$.
Regarding the parameters $\{C_j\}$, we see that $C_1=A_1$ and $C_4=B_4$, and by symmetry, $C_2=-C_3$. The parameters $\{D_j\}$ satisfy $\gamma(D_j)=-1$ for $j\in\{1, 2, 3, 4\}$. By dividing the reduced tangent line equation by $A(u)$ and $B(u)$ respectively, we obtain the reduced parameterization conditions that must be satisfied at the tangency points; see Table \ref{tab:ReducedParaConds}. The solution to this system of equations gives the parameterization which corresponds to the desired limit shape. The solution is unique up to a real M\"{o}bius transform.

\begin{table}[tb]
    \centering
    \begin{tabular}{crr}
        \toprule
        Parameter & \begin{tabular}{l}
            Cartesian boundary \\
            condition
        \end{tabular} & \begin{tabular}{l}
            Reduced parameteri-\\
            zation condition 
        \end{tabular} \\
        \midrule
        $D_1$ & $-x+y+1=0$ & $\frac{C(D_1)}{B(D_1)}-1=0$\\
        $D_1$ & & $\gamma(D_1)+1=0$\\
        $A_2$ & $y-1=0$ & $\frac{C(A_2)}{B(A_2)}+1=0$\\
        $B_1$ & $x-\frac{3}{2}=0$ & $\frac{C(B_1)}{A(B_1)}+\frac{3}{2}=0$\\
        $D_2$ & $-x+y+\frac{1}{6}=0$ & $\frac{C(D_2)}{B(D_2)}-\frac{1}{6}=0$\\
        $D_2$ & & $\gamma(D_2)+1=0$\\
        $B_2$ & $x-\frac{3}{4}=0$ & $\frac{C(B_2)}{A(B_2)}+\frac{3}{4}=0$\\
        \bottomrule
    \end{tabular}
    \caption{Boundary conditions imposed by $A_j, B_j, D_j$ on the boundary $\partial\Omega$.}
    \label{tab:ReducedParaConds}
\end{table}

\begin{figure}
\centering
\begin{minipage}{.45\textwidth}
  \centering
  \includegraphics[width=0.9\linewidth]{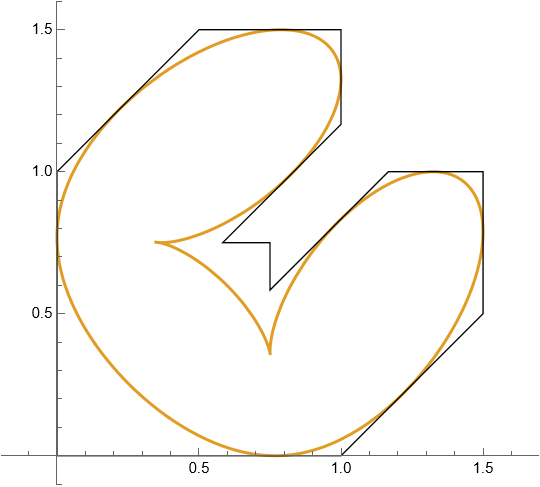}
\end{minipage}%
\begin{minipage}{.55\textwidth}
  \centering
  \includegraphics[width=0.9\linewidth]{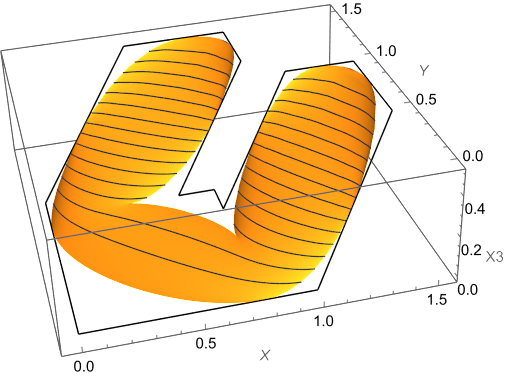}
\end{minipage}
\caption{The arctic curve $\partial\mathcal{L}$ of a uniform lozenge tiling of the domain $\Omega$ (see Figure \ref{fig:DoubleCuspBoundarySetup}), and the corresponding height function in $\mathbb{R}^3$. Compare with the simulation in Figure \ref{fig:DoubleCuspSimulation}.}
\label{fig:DoubleCuspLimitshape}
\end{figure}

With the parameters found, we can use translated copies of $\arg(u)$ to construct harmonic extensions of $s, t, c$ from $\mathbb{R}$ to $\mathbb{H}$ satisfying the boundary values of Table \ref{tab:BoundaryConds}. The resulting expressions are quite bulky and omitted for brevity. Finally, the coordinates $x(u)$ and $y(u)$ are given by Formula (\ref{eq:xycoords}) and the height function is obtained from the tangent plane equation. Putting everything together and plotting $(x, y, h)$ for all $u\in\mathbb{H}$, we obtain the limit shape shown in Figure \ref{fig:DoubleCuspLimitshape}.
%\begin{align*}
    %s(u)=&\,\frac{1}{\pi}\Big(\arg(u-a_{12})-\arg(u-a_{11})+\arg(u-a_9)-\arg(u-a_8)\\&+\arg(u-a_6)-\arg(u-a_5)+\arg(u-a_3)-\arg(u-a_2)\Big),\\[5pt]
    %t(u)=&\,\frac{1}{\pi}\Big(\arg(u-a_{11})-\arg(u-a_{10})+\arg(u-a_8)-\arg(u-a_7)\\&+\arg(u-a_5)-\arg(u-a_4)+\arg(u-a_2)-\arg(u-a_1)\Big),\\[5pt]
    %c(u)=&\,\frac{1}{\pi}\Big(-\arg(u-a_{11})+\frac{3}{2}\arg(u-a_{10})-\arg(u-a_9)-\frac{1}{6}\arg(u-a_8)\\&+\frac{3}{4}\arg(u-a_7)-\frac{3}{4}\arg(u-a_6)+\frac{1}{6}\arg(u-a_5)+\arg(u-a_4)\\&-\frac{3}{2}\arg(u-a_3)+\arg(u-a_2)\Big).
%\end{align*}

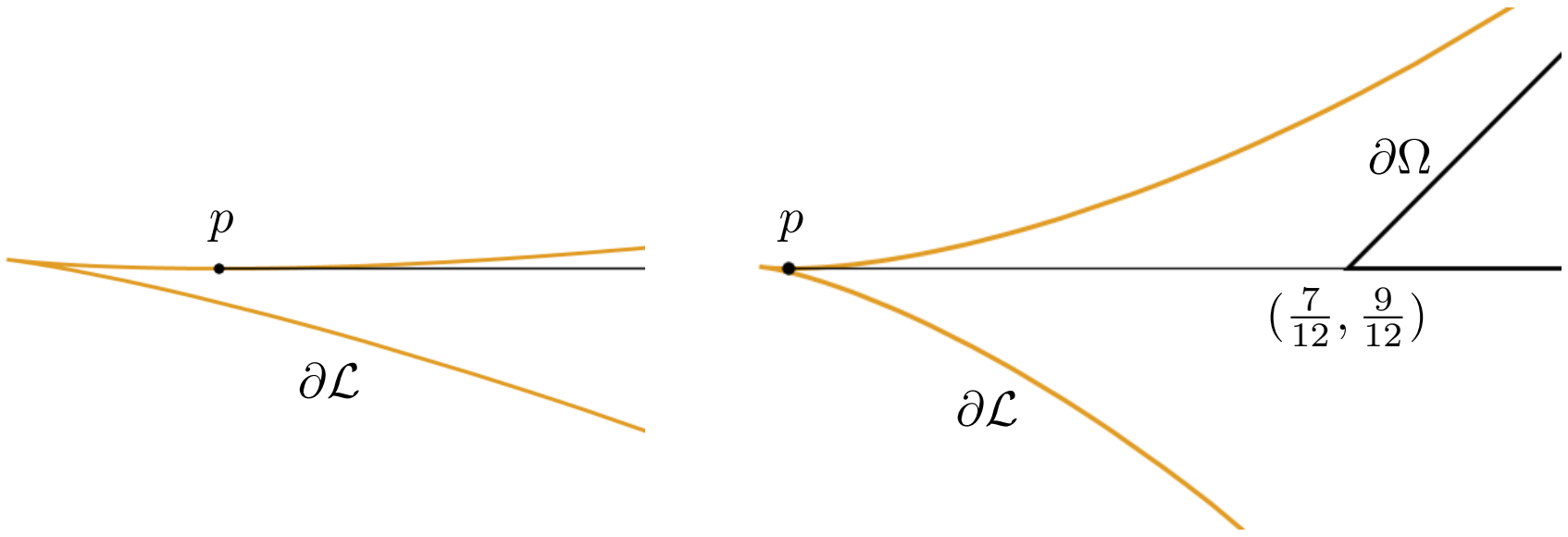
\begin{figure}[tb]
\centering
\begin{minipage}{0.45\textwidth}
    \begin{tikzpicture}[scale=1]
        %insert picture
        \node (pic) at (0,0) {\includegraphics[width=0.9\linewidth]{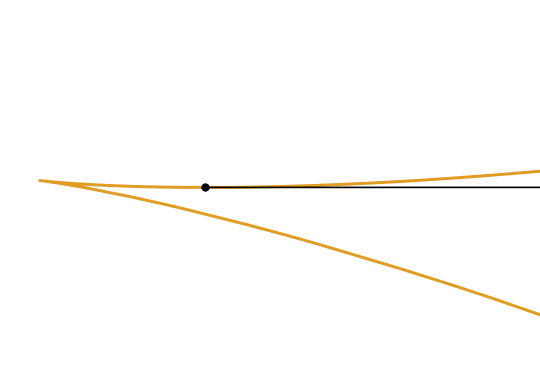}};
        %points
        \draw[color=black] (-0.57,0.3) node {$p$};
        \draw[color=black] (0.2,-0.8) node {$\partial\mathcal{L}$};
    \end{tikzpicture}
    \end{minipage}%
\begin{minipage}{0.55\textwidth}
    \begin{tikzpicture}[scale=1]
        %insert picture
        \node (pic) at (0,0) {\includegraphics[width=0.9\linewidth]{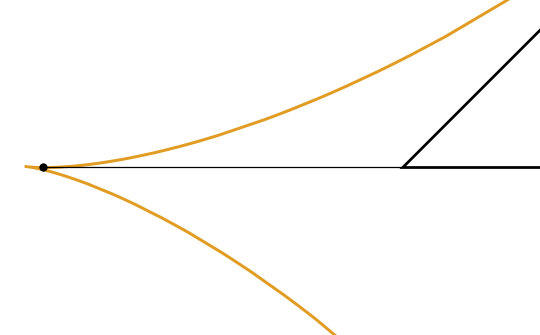}};
        %points
        \draw[color=black] (-2.5,0.3) node {$p$};
        \draw[color=black] (1.47,-0.35) node {$(\frac{7}{12},\frac{9}{12})$};
        \draw[color=black] (-1.1,-1) node {$\partial\mathcal{L}$};
        \draw[color=black] (1.85,0.8) node {$\partial\Omega$};
    \end{tikzpicture}
    \end{minipage}
\caption{Enhanced plots of the left cusp. The horizontal line segment is tangent to $\partial\mathcal{L}$ at $p=(x(a_7), y(a_7))$. The right cusp has similar plots, reflected along the diagonal.}
\label{fig:EnhancedCusps}
\end{figure}

If we extend a horizontal line segment from $(\frac{7}{12},\frac{9}{12})\in\partial\Omega$ to the left, it will intersect the arctic curve $\partial\mathcal{L}$ at the point $p=(x(a_7), y(a_7))=(0.3685\ldots, 0.75)$; see Figure \ref{fig:EnhancedCusps}. This horizontal line indicates where the shift of frozen facets occurs. The left cusp is located further left along $\partial\mathcal{L}$, meaning that both cusps are located in the same frozen facet. Therefore, we have a proper double cusp situation.

\section{Doubly connected regions}\label{sec:DoublyConnectReg}

Doubly connected regions are conformally equivalent to annuli. If the liquid region $\mathcal{L}$ is doubly connected, we can no longer work with harmonic extensions from the real line $\mathbb{R}$ to the upper half plane $\mathbb{H}$ as in \cite{KenyonPrauseGradientvariational}. Instead, we have to use a similar approach to Section 2.3 in \cite{KenyonPrauseHarmonicity} and Section 3.2 in \cite{KuchumovHarmonic}, where the uniformizing domain is an annulus in $\mathbb{C}$. We choose the annulus $\mathbb{A}=[-1, 1]\times[0, \tau]/\!\sim$, where $\sim$ identifies the left and right boundaries of $\mathbb{A}$, and $\tau\in i\mathbb{R}_+$. We can construct harmonic extensions from the lower and upper boundaries of $\mathbb{A}$ to $\mathbb{A}$ using arguments of elliptic functions.

\subsection{Elliptic functions}

Elliptic functions are meromorphic functions that are periodic in two distinct directions in $\mathbb{C}$ \cite{WhittakerWatson}. More precisely, let $\omega_1, \omega_2$ be non-zero complex numbers with $\mathrm{Im}(\omega_1/\omega_2)\neq 0$, meaning $\omega_1, \omega_2$ are $\mathbb{R}$-linearly independent in $\mathbb{C}$. A function $f$ is called \textit{doubly periodic} if
\begin{equation}
    f(z)=f(z+2\omega_1) \text{ and } f(z)=f(z+2\omega_2)
\end{equation}
for any $z$ for which $f$ exists. We call $\omega_1$ and $\omega_2$ \textit{half-periods}, and they fulfill the same purpose as the half periods of singly periodic functions such as sine, cosine, and tangent. Taking integer multiples of $2\omega_1$ and $2\omega_2$ we can construct a lattice over $\mathbb{C}$. In turn, this lattice forms parallelograms which are called \textit{period-parallelograms}. The smallest such parallelogram is called a \textit{fundamental period-parallelogram}. If $f$ is doubly periodic, then $f$ attains the same values in each fundamental period-parallelogram, creating a congruence relation. If a doubly periodic function is also meromorphic, then it is called an \textit{elliptic function}. There are several ways to construct elliptic functions; we will use the Weierstrass elliptic functions because they have some convenient properties. 

Perhaps the most famous elliptic function is the Weierstrass $\wp$-function, defined as
\begin{equation}
    \wp(z)=\frac{1}{z^2}+\sum_{\lambda\in\Lambda\setminus\{0\}}\left(\frac{1}{(z-\lambda)^2}-\frac{1}{\lambda^2}\right),
\end{equation}
where $\Lambda=\{2n\omega_1+2m\omega_2:n, m\in\mathbb{Z}\}$ denotes the lattice. This function is meromorphic in $\mathbb{C}$. Using the Weierstrass $\wp$-function, we can define the Weierstrass $\zeta$-function by
\begin{equation}
    \frac{d\zeta(z)}{dz}=-\wp(z),
\end{equation}
with the additional constraint that $\lim_{z\to0}\zeta(z)-1/z=0$. The Weierstrass $\zeta$-function is not elliptic but meromorphic and quasi-periodic, satisfying the identity $\zeta(z+2\omega_j)=\zeta(z)+2\eta_j$, where $\eta_j=\zeta(\omega_j)$. It is also an odd function. Using $\zeta(z)$, we can define the final function of the trio, the Weierstrass $\sigma$-function, by
\begin{equation}
    \frac{d}{dz}\log(\sigma(z))=\zeta(z),
\end{equation}
with the additional constraint that $\lim_{z\to0}\sigma(z)/z=1$. Like $\zeta(z)$, $\sigma(z)$ is not elliptic but meromorphic and quasi-periodic, satisfying the identity $\sigma(z+2\omega_j)=-e^{2\eta_j(z+\omega_j)}\sigma(z)$. By integrating $\wp(z)$ twice term-wise and taking the exponential, we obtain a product formula for $\sigma(z)$:
\begin{equation}\label{eq:sigmaProductFormula}
    \sigma(z)=z\prod_{\lambda\in\Lambda\setminus\{0\}}\Big(1-\frac{z}{\lambda}\Big)\exp\Big(\frac{z}{\lambda}+\frac{z^2}{2\lambda^2}\Big).
\end{equation}
For our purposes, $\sigma(z)$ is important because every elliptic function can be written as a quotient of Weierstrass $\sigma$-functions.

\begin{theorem}[Subsection 20.53 in \cite{WhittakerWatson}]\label{thm:ellipticity}
    Let $f$ be an elliptic function and let $a_1, \ldots, a_n\in\mathbb{C}$ be zeros of $f$ located in a fundamental period-parallelogram $\mathbb{F}$. Choose the points $b_1, \ldots, b_n\in\mathbb{C}$ (not necessarily in $\mathbb{F}$) such that every pole of $f$ in $\mathbb{F}$ is congruent to at least one point $b_j$, and that they satisfy
    \[\sum_{j=1}^n a_j=\sum_{j=1}^n b_j.\] 
    Then
    \[f(z)=C\frac{\prod_{j=1}^n\sigma(z-a_j)}{\prod_{j=1}^n\sigma(z-b_j)},\]
    where $C\in\mathbb{C}$ is some multiplicative constant. 
\end{theorem}

%\begin{proof}
    %Since $\sigma(0)=0$, it follows that the quotient
    %\[\frac{\prod_{j=1}^n\sigma(z-a_j)}{\prod_{j=1}^n\sigma(z-b_j)}\]
    %has exactly the same zeros and poles as $f$. Furthermore, by the quasi-periodic property of $\sigma(z)$, we see that increasing $z$ by $2\omega_j$ is the same as multiplying the quotient by
    %\[\frac{\prod_{j=1}^n \exp(2\eta_j(z-a_j+\omega_j))}{\prod_{j=1}^n \exp(2\eta_j(z-b_j+\omega_j))}=\exp\Big(\sum_{j=1}^n (b_j-a_j)\Big)=1.\]
    %Therefore, the quotient is doubly periodic and consequently elliptic. Consider the function
    %\[f(z)\Big/\frac{\prod_{j=1}^n\sigma(z-a_j)}{\prod_{j=1}^n\sigma(z-b_j)}.\]
    %This is an elliptic function that has no zeros or poles, and is therefore bounded in $\mathbb{F}$. In other words, we have a bounded analytic function in $\mathbb{C}$ which by Liouville's theorem is constant. Therefore
    %\[f(z)=C\frac{\prod_{j=1}^n\sigma(z-a_j)}{\prod_{j=1}^n\sigma(z-b_j)},\]
    %as wanted.
%\end{proof}

\subsection{Harmonic measures on annuli}\label{subsec:HarmonicMeasures}
The doubly connected domains we examine have an outer boundary and an inner boundary. When mapping the liquid region $\mathcal{L}$ to $\mathbb{A}$, we map the outer boundary to the lower line segment $[-1, 1]$ and the inner boundary to the upper line segment $[-1+\tau, 1+\tau]$. We need to construct harmonic extensions from these line segments to the interior of $\mathbb{A}$, which can be done using arguments of elliptic functions.

The expression
\begin{equation}
    \frac{1}{\pi}\Big(\arg(z-a_2)-\arg(z-a_1)\Big)
\end{equation}
is equal to $1$ when $z\in(a_1, a_2)$, equal to $0$ when $z\in\mathbb{R}\setminus[a_1, a_2]$, and harmonic in $\mathbb{H}$. It is therefore a harmonic measure on $(a_1, a_2)$ in $\mathbb{H}$. The analogue of this construction in the annulus $\mathbb{A}$ is
\begin{equation}\label{eq:harmonicMeasure}
    f(z)=\frac{1}{\pi}\arg\left(\frac{\sigma(z-a_2)}{\sigma(z-a_1)}\right),
\end{equation}
where we choose the half-periods to be $(\omega_1, \omega_2)=(1, \tau)$ with $\tau\in i\mathbb{R}_+$. It is equal to $1$ on the interval $(a_1, a_2)$ and $0$ in $[-1, 1]\setminus [a_1, a_2]$. However, due to the quasi-periodicity of $\sigma(z)$, $f(z)$ is not equal to $0$ on the line segment $[-1+\tau, 1+\tau]$, but equal to some non-zero constant. We can amend this discrepancy by adding the harmonic term $\delta\mathrm{Im}(z)$ to $f(z)$ for some appropriately chosen $\delta\in\mathbb{R}$, which results in a harmonic measure on $(a_1, a_2)$ in $\mathbb{A}$. By adding multiple of these harmonic measures together, we can construct harmonic extensions from the lower line segment $[-1, 1]$ to $\mathbb{A}$. 

The upper line segment $[-1+\tau, 1+\tau]$ is dealt with in a similar fashion. The naive approach is to first construct a harmonic measure on the lower line segment in $\mathbb{A}$ and then reflect it in the imaginary direction and translate it by $+\tau$. This construction results in upper boundary values which have flipped sign due to the branch cut of $\arg(z)$. Fortunately, this discrepancy is not present arbitrarily close to the upper boundary. Therefore, we simply define the upper boundary values of the construction to be equal to the limiting value as $z$ approaches the boundary from below. This results in a genuine harmonic measure on $(a_1+\tau, a_2+\tau)$ in $\mathbb{A}$. The required transformation is $z\mapsto \bar{z}+\tau$. To avoid working with the conjugate of $z$, we use the following identity.

\begin{proposition}\label{prop:reflectionTransform}
    For $f$ defined according to Equation \textnormal{(\ref{eq:harmonicMeasure})}, we have $f(\Bar{z}+\tau)=-f(z-\tau)$ for every $z\in\mathrm{int}(\mathbb{A})$. 
\end{proposition}

\begin{proof}%\textbf{(AI-assisted, ChatGPT 5.5, 9.9.2026)}\\
    For generality, we assume that $\omega_1\in\mathbb{R}_+$, $\omega_2\in i\mathbb{R}_+$ and let $\mathbb{F}$ denote the fundamental period-parallelogram. Notice that  the lattice $\Lambda$ is invariant under conjugation with this choice of $\omega_1$ and $\omega_2$. Define the function
    \[F(z)=\frac{\sigma(z-a_2)}{\sigma(z-a_1)},\]
    which satisfies $f(z)=\frac{1}{\pi}\arg(F(z))$. By taking the conjugate of Formula (\ref{eq:sigmaProductFormula}), we obtain
    \begin{align*}
        \overline{\sigma(z)}&=\bar{z}\prod_{\lambda\in\Lambda\setminus\{0\}}\Big(1-\frac{\bar{z}}{\bar{\lambda}}\Big)\exp\Big(\frac{\bar{z}}{\bar{\lambda}}+\frac{\bar{z}^2}{2\bar{\lambda}^2}\Big)\\
        &=\bar{z}\prod_{\lambda\in\Lambda\setminus\{0\}}\Big(1-\frac{\bar{z}}{\lambda}\Big)\exp\Big(\frac{\bar{z}}{\lambda}+\frac{\bar{z}^2}{2\lambda^2}\Big)\\
        &=\sigma(\bar{z}).
    \end{align*}
    Now,
    \begin{align*}
        F(\bar{z}+\omega_2)&=\frac{\sigma(\bar{z}+\omega_2-a_2)}{\sigma(\bar{z}+\omega_2-a_1)}=\overline{\phantom{.}\frac{\sigma(z-\omega_2-a_2)}{\sigma(z-\omega_2-a_1)}\phantom{.}}\\
        &=\overline{F(z-\omega_2)}.
    \end{align*}
    Taking the argument of both sides, we see that
    \[\arg(F(\bar{z}+\omega_2))\equiv-\arg(F(z-\omega_2))\quad(\mathrm{mod}\:2\pi).\]
    Since we are using the principal branch of $\arg(z)$, these expressions differ by $2\pi$ when $F(z-\omega_2)\in\mathbb{R}_-$. This can only happen when $z$ is in the upper boundary of $\mathbb{F}$ (where $F(z-\omega_2)$ attains real values), but we are not considering those points. Therefore,
    \[\arg(F(\bar{z}+\omega_2))=-\arg(F(z-\omega_2)),\]
    and we end up with the identity we wanted,
    \[f(\bar{z}+\omega_2)=-f(z-\omega_2).\]
\end{proof}

When constructing the harmonic extensions from $\partial\mathbb{A}$ to $\mathbb{A}$ that correspond to the boundaries in which we are interested, it turns out that they are equal to
\begin{equation}\label{eq:GeneralEllipticExpression}
    \frac{1}{\pi}\arg(f(z))+\delta\mathrm{Im}(z),
\end{equation}
where $f(z)$ is an elliptic function and $\delta\in\mathbb{R}$. This result follows from Theorem \ref{thm:ellipticity}. Since $f(z)$ is periodic in the real direction and $\mathrm{Im}(z)$ is constant in the real direction, the boundary values of Expression (\ref{eq:GeneralEllipticExpression}) on the left and right boundaries of $\mathbb{A}$ are equal. In theory, one could simply find the correct $f(z)$ and $\delta$ and continue from there, as in \cite{KuchumovHarmonic}. However, this approach can be cumbersome for the generality we want to achieve. Using the harmonic measures outlined in this subsection to construct harmonic extensions is both systematic and visual.

\subsection{Elliptic reduced parameterization}

Consider the annulus $\mathbb{A}$. The covering map $z(u)$ is an elliptic function with $\{a+b\,\tau : a\in[-1,1], b\in[0, 2]\}$ as fundamental period-parallelogram, and by Equation (\ref{eq:zgammaMobius}), so is $\gamma(u)$. We define
\begin{align}
    A(u)&=K_A\prod_j \sigma(u-A_j),\\
    B(u)&=K_B\prod_j \sigma(u-B_j),\\
    C(u)&=K_C\prod_j \sigma(u-C_j),
\end{align}
where $K_A, K_B, K_C\in\mathbb{C}$ and $A_j, B_j, C_j\in\partial\mathbb{A}$, $j\in\{1, \ldots, n\}$. We may assume $K_A=1$ without loss of generality. Consequently,
\begin{equation}
    \gamma(u)=\frac{A(u)}{B(u)}=\frac{1}{K_B}\frac{\prod_j \sigma(u-A_j)}{\prod_j \sigma(u-B_j)}.
\end{equation}
It is important to make sure $\sum_jA_j=\sum_jB_j$ so that $\gamma(u)$ is elliptic by Theorem \ref{thm:ellipticity}. We use logarithmic differentiation on $\gamma(u)=\frac{A(u)}{B(u)}$ and get
\begin{equation*}
    \gamma_u=\frac{A(u)}{B(u)}\Big(\sum_j \zeta(u-A_j)-\sum_j \zeta(u-B_j)\Big).
\end{equation*}
By combining $s_u=s_\gamma \gamma_u$ and $t_u=t_\gamma \gamma_u$ with equations (\ref{eq:gammasDependancy}) and (\ref{eq:gammatDependancy}), we get
\begin{align}
    s_u&=\frac{i}{2\pi}\frac{A(u)}{A(u)+B(u)}\Big(\sum_j \zeta(u-A_j)-\sum_j \zeta(u-B_j)\Big),\\
    t_u&=\frac{i}{2\pi}\frac{B(u)}{A(u)+B(u)}\Big(\sum_j \zeta(u-A_j)-\sum_j \zeta(u-B_j)\Big),\\
    c_u&=\frac{i}{2\pi}\frac{C(u)}{A(u)+B(u)}\Big(\sum_j \zeta(u-A_j)-\sum_j \zeta(u-B_j)\Big).\label{eq:cReducedParaFormula}
\end{align}
The constants $K_B$ and $K_C$ are found using the same method as in Section \ref{sec:ReducedParam}, and thus have formulas which are analogues of equations (\ref{eq:K_Bformula}) and (\ref{eq:K_Cformula}). For $u_0$ satisfying $\gamma(u_0)=-1$ and $A_k$ satisfying $C(A_k)\neq 0$, we have
\begin{equation*}
    \left\{\begin{aligned}
        K_A&=1,\\
        K_B&=-\frac{\prod_j \sigma(u_0-A_j)}{\prod_j \sigma(u_0-B_j)},\\
        K_C&=J(A_k)\frac{B(A_k)}{\prod_j\sigma(A_k-C_j)},
    \end{aligned}\right.
\end{equation*}
where $J(A_k)$ is the jump size of $c(u)$ at $u=A_k$.

To find the parameters $A_j, B_j, C_j$ that correspond to the conformal structure of the liquid region, we use the same procedure as in Subsection \ref{subsec:DoubleCuspExample}: We examine the boundary $\partial\Omega$ and obtain conditions in the form of a system of equations. When satisfied, these equations uniquely determine the conformal structure up to translation in the real direction.

\section{Examples of doubly connected limit shapes}\label{sec:Examples}

We consider domains consisting of hexagons with a hexagonal or rhombic hole located on the symmetry diagonal $y=x$. As demonstrated in Subsection \ref{subsec:DoubleCuspExample}, the reduced parameterization involves several diagrams and tables. The amount is even greater when considering doubly connected domains. As such, the diagrams and tables corresponding to the limit shapes of this section can be found in appendices \ref{app:figures} and \ref{app:tables}, respectively.

\subsection{Hexagon with centered hexagonal hole}\label{subsec:CentHexHole}

\begin{figure}
\centering
\begin{minipage}{.5\textwidth}
  \centering
  \begin{tikzpicture}[scale=1.8]
        %hexagon
        \draw (0,0)--(1,0)--(2,1)--(2,2)--(1,2)--(0,1)--(0,0);
        %inner hexagon
        \draw (0.7,0.7)--(1,0.7)--(1.3,1)--(1.3,1.3)--(1,1.3)--(0.7,1)--(0.7,0.7);
        %coordinates
        \draw (-0.2,-0.15) node {$(0, 0)$};
        %\draw (1.2,-0.15) node {$(T_O, 0)$};
        %\draw (2,1) node[anchor=west] {$(2, 2-T_O)$};
        \draw (2.2,2.15) node {$(2, 2)$};
        %\draw (0.6,2.15) node {$(2-T_O, 2)$};
        %\draw (0,1) node[anchor=east] {$(0, T_O)$};
        %arrow
        %\draw [->] (2.1,1.5)--(2.1,1.8);
        %ABCD
        \draw (0.5,0) node[anchor=north] {$A$};
        \draw (1.45,0.4) node[anchor=west] {$B$};
        \draw (2,1.5) node[anchor=west] {$A$};
        \draw (1.5,2) node[anchor=south] {$A$};
        \draw (0.55,1.6) node[anchor=east] {$B$};
        \draw (0,0.5) node[anchor=east] {$A$};
        \draw (0.85,0.55) node {$C$};
        \draw (1.23,0.77) node {$D$};
        \draw (1.45,1.15) node {$C$};
        \draw (1.15,1.45) node {$C$};
        \draw (0.77,1.23) node {$D$};
        \draw (0.55,0.85) node {$C$};
        %Omega
        \draw (1.85,1.85) node {$\Omega$};
    \end{tikzpicture}
\end{minipage}%
\begin{minipage}{.5\textwidth}
  \centering
  \includegraphics[width=0.8\linewidth]{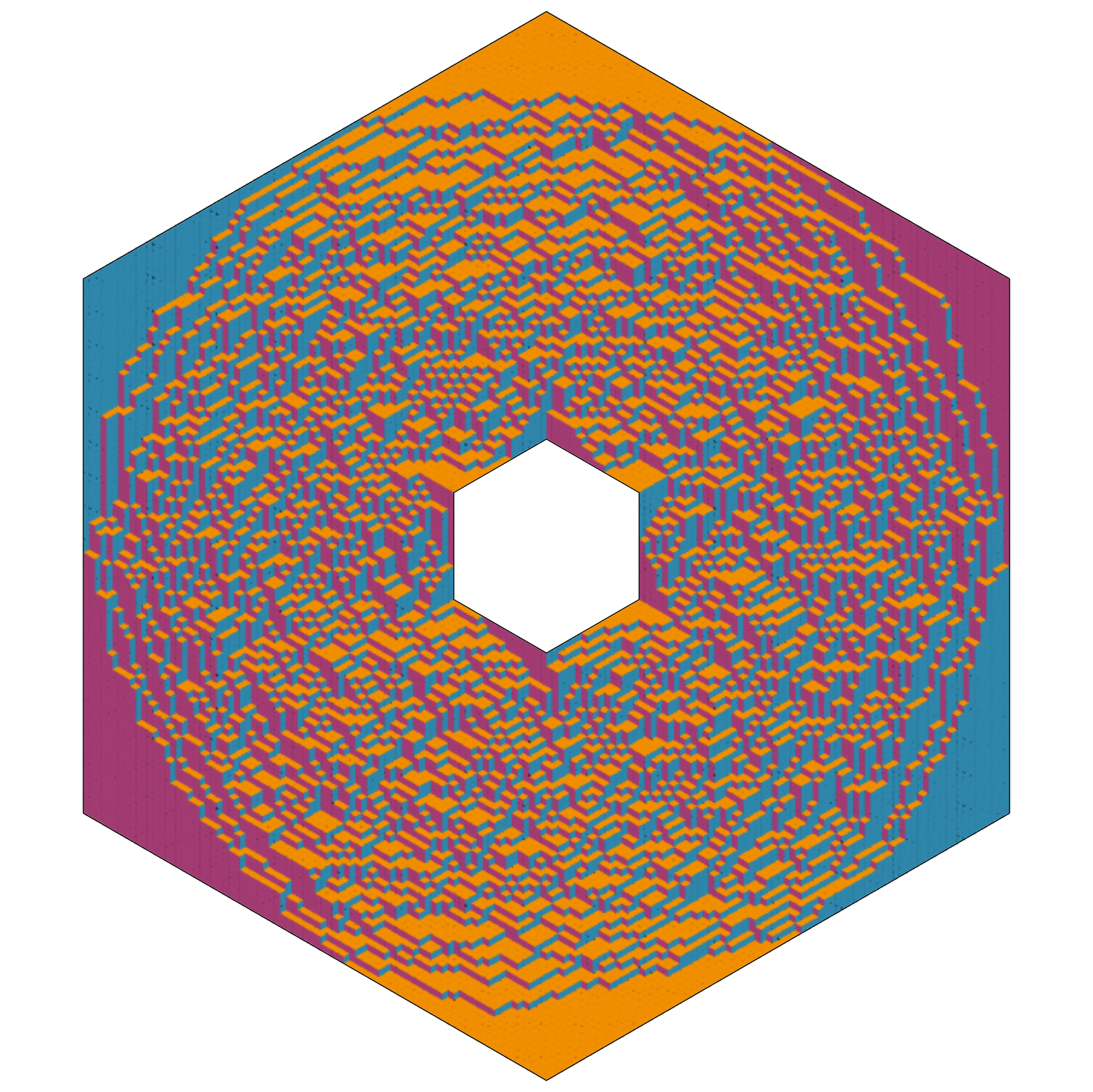}
\end{minipage}
\caption{Left: $A\times B\times A$-hexagon with a centered $C\times D\times C$-hexagonal hole. Right: Simulation of a uniform tiling of a regular hexagon with a centered regular hexagonal hole. The ratio between the side lengths of the inner hexagon and outer hexagon is $1/5$.}
\label{fig:SimRegHex}
\end{figure}
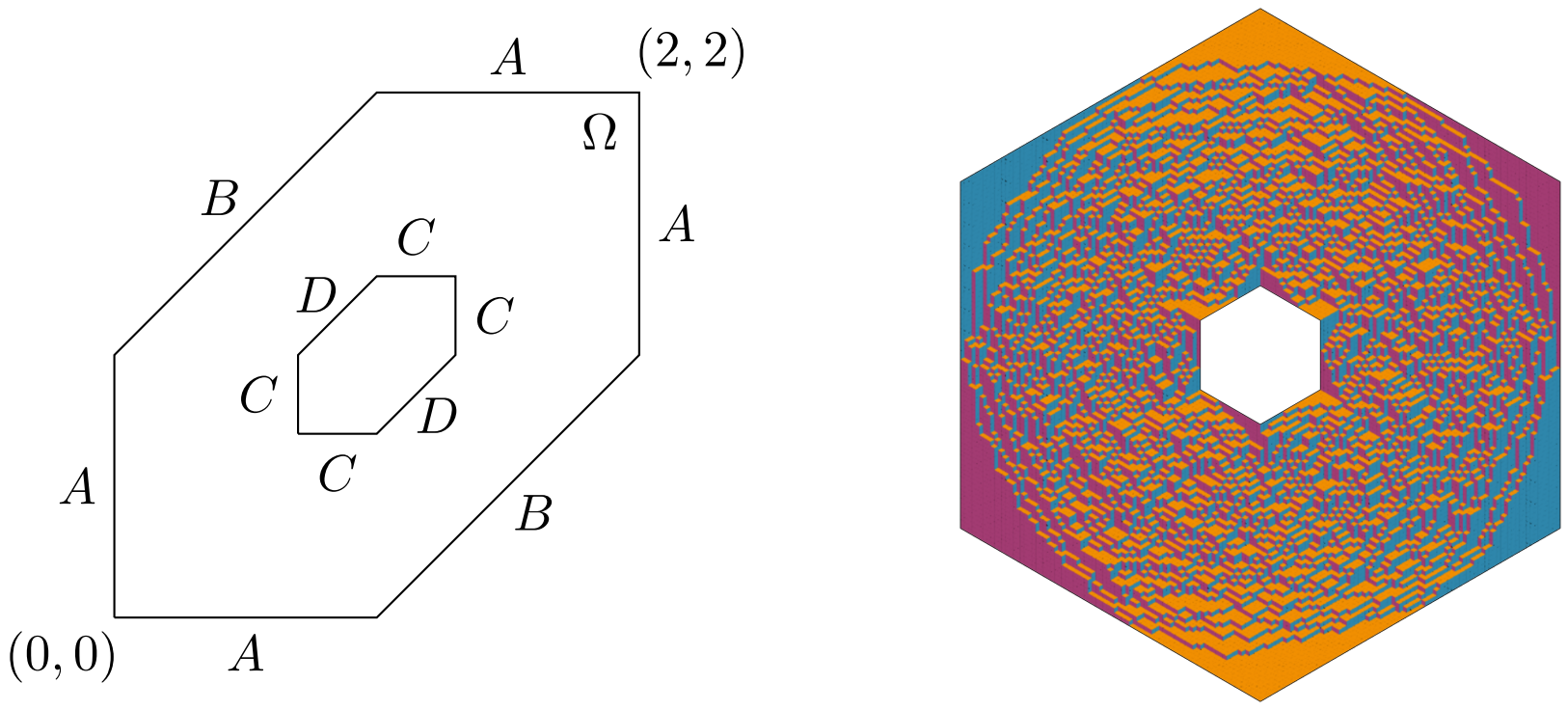

Consider an $A\times B\times A$-hexagon with a $C\times D\times C$-hexagonal hole located in the center of the outer hexagon. We normalize so that the outer hexagon is contained in a square with side length 2; see Figure \ref{fig:SimRegHex}. Define the following parameters:
\begin{equation*}
    \left\{\begin{aligned}
        T_O&=A, &&0<T_O<2,\\
        L_I&=\frac{D}{\sqrt{2}}, && 0<L_I<2-T_O,\\
        T_I&=C, && \max\{0, 2L_I-(2-T_O)\}<T_I<\min\{T_O, 2L_I\}.
    \end{aligned}\right.
\end{equation*}
This particular definition of parameters is made because it is easy to incorporate them in the plane equations of the boundary value tables. The restrictions on $T_O, L_I, T_I$ are placed in order for the domain $\Omega$ to have a non-empty liquid region $\mathcal{L}$ and a reasonable hole that does not degenerate into a rhombus, which is discussed in Subsection \ref{subsec:CentRhombicHole}.

We expect there to be 6 frozen facets around the outer boundary and 12 frozen facets around the inner boundary as in Figure \ref{fig:SimRegHex}. Thus, we require a covering map of degree 6 to parameterize the liquid region $\mathcal{L}$. Since the expected $\mathcal{L}$ is doubly connected, we choose the annulus $\mathbb{A}=[-1, 1]\times[0, \tau]/\!\sim$ as our uniformizing domain, and so the covering map $z(u)$ is an elliptic function of order 6.

\begin{figure}
\centering
\begin{minipage}{.4\textwidth}
  \centering
  \includegraphics[width=0.9\linewidth]{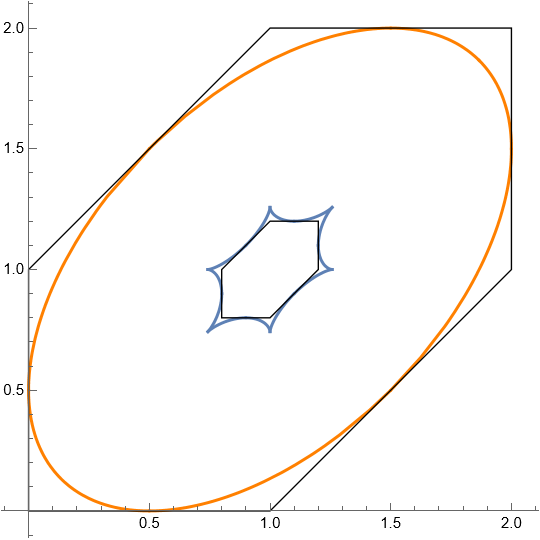}
\end{minipage}%
\begin{minipage}{.6\textwidth}
  \centering
  \includegraphics[width=0.9\linewidth]{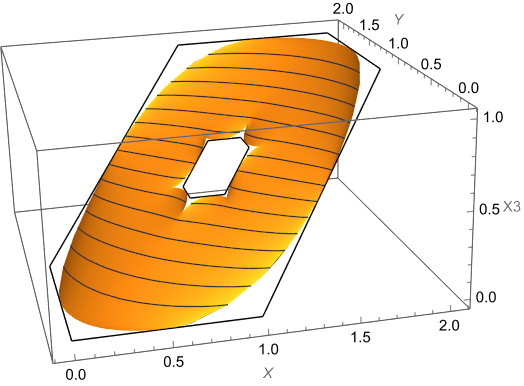}
\end{minipage}
\caption{The arctic curve $\partial\mathcal{L}$ of a uniform lozenge tiling of a regular hexagon with a centered regular hexagonal hole, and the corresponding height function in $\mathbb{R}^3$. See Figure \ref{fig:SimRegHex} for a simulation.}
\label{fig:RegHexHoleLimitshape}
\end{figure}

Since the arctic curve $\partial\mathcal{L}$ consists of two disconnected parts, we need to construct two boundary condition tables that correspond to the outer and inner boundary; see tables \ref{tab:NonRegHexHoleOuter} and \ref{tab:NonRegHexHoleInner} respectively. To keep the notation compact, we omit $+\tau$ from the inner boundary condition table. We will later apply the transformation $u\mapsto\bar{u}+\tau$ using Proposition \ref{prop:reflectionTransform} to remedy this.

The parameters $A_j, B_j, C_j, D_j$ are set up according to the reduced parameterization; see Figure \ref{fig:RegHexHoleSetup}. The diagonal symmetry along $y=x$ and antidiagonal symmetry along $y=-x+2$ reduces the amount of parameters considerably. It follows that $D_1=-D_2$ and $D_3=-D_4$, as well as $D_2=1/2$ and $D_4=1/2$. As for the rest, we rename $A_2$ to $K_1$, $A_5$ to $K_2$ and $B_5$ to $K_3$, ending up with Figure \ref{fig:RegHexHoleSetup2} after taking the symmetries into account. We can reduce the amount of parameters further by invoking Theorem \ref{thm:ellipticity} together with the ellipticity of $\gamma(u)$, giving us $K_3=K_1+K_2$. The parameters $C_j$ correspond to points with tangent lines passing through the origin, which happens at $B_1, A_2, \pm1+\tau,0+\tau$ and two additional points which are symmetrically placed in the intervals $(B_3, D_3)$ and $(D_4, A_6)$ on the inner boundary. We let $C_6$ denote the one located in $(D_4, A_6)$. To find $K_B$ we choose the point $u_0=D_1$ and to find $K_C$ we choose $A_k=A_1$ with $J(A_k)=-2$.

Now we are ready to impose the boundary conditions to find the unknown parameters. The result is shown in Table \ref{tab:NonRegHexHoleBoundaryconds}. We are left with 4 equations and 4 unknown parameters: $K_1, K_2, C_6, \tau$. The limit shape is in turn constructed by harmonically extending tables \ref{tab:NonRegHexHoleOuter} and \ref{tab:NonRegHexHoleInner} to $\mathbb{A}$ using the method outlined in Subsection \ref{subsec:HarmonicMeasures}, and plotting $(x, y, h)$ for all $u\in\mathbb{A}$. See figures \ref{fig:RegHexHoleLimitshape} and \ref{fig:IrregHexHoleLimitshape} for two examples.

\subsection{Hexagon with centered rhombic hole}\label{subsec:CentRhombicHole}

If $T_I=2L_I$, the hexagonal hole degenerates into a rhombus. The number of facets around the hole decreases from 12 to 6, and we require a new boundary condition table and a new setup of parameters. The expected limit shape has 12 facets in total, making $z(u)$ an elliptic function of order 4. The outer boundary conditions are given by Table \ref{tab:RhombicHoleOuter} and the inner boundary conditions are given by Table \ref{tab:RhombicHoleInner}.

\begin{figure}
\centering
\begin{minipage}{.4\textwidth}
  \centering
  \includegraphics[width=0.9\linewidth]{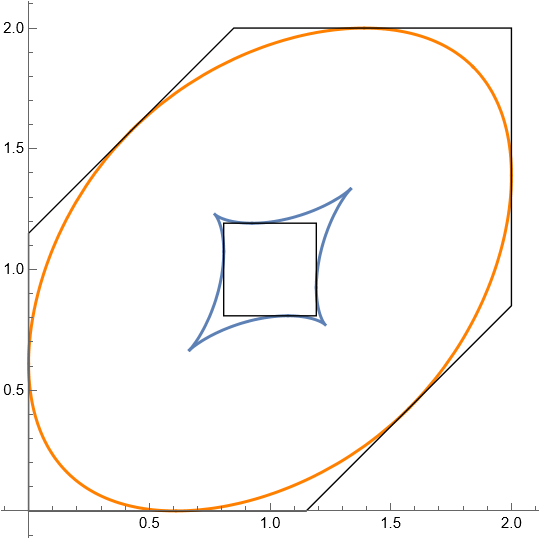}
\end{minipage}%
\begin{minipage}{.6\textwidth}
  \centering
  \includegraphics[width=0.9\linewidth]{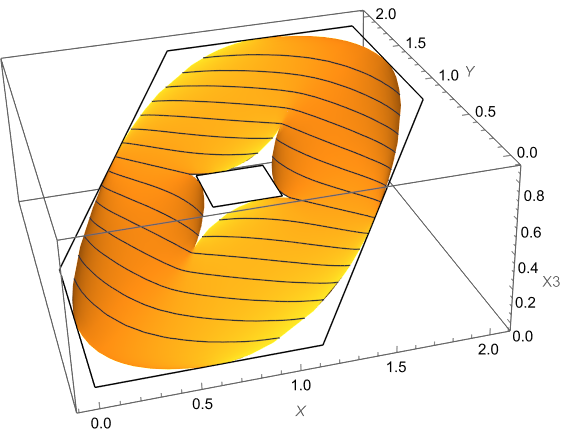}
\end{minipage}
\caption{The arctic curve $\partial\mathcal{L}$ of a uniform lozenge tiling of an irregular hexagon with a centered rhombic hole, and the corresponding height function in $\mathbb{R}^3$. See Figure \ref{fig:SimIrregHex} for a simulation.}
\label{fig:IrregHexRhombusLimitshape}
\end{figure}

Again, we expect symmetry along both the diagonal $y=x$ and the antidiagonal $y=-x+2$ and place the parameters $A_j, B_j, D_j$ around the boundary according to the reduced parameterization; see Figure \ref{fig:RhombicHoleSetup}. We rename $A_2$ to $K_1$ and $A_4$ to $K_2$; see Figure \ref{fig:RhombicHoleSetup2}. The ellipticity condition of $\gamma(u)$ gives us $K_2=1/2-K_1$. By symmetry, $D_1=-1/2$ and $D_2=1/2$. Along the inner boundary, there are no diagonal tangents between $A_3$ and $B_3$, leaving $\pm1+\tau$ and $0+\tau$ as the only points with both diagonal tangents and tangents passing through the origin. We assign these points to $C_3$ and $C_4$ together with $C_1=B_1$ and $C_2=A_2$ from the outer boundary. This leaves only two unknown parameters: $K_1$ and $\tau$. The boundary conditions are shown in Table \ref{tab:RhombicHoleBoundaryconds}. The restrictions placed on the parameters $T_O, T_I$ are now $0<T_O<2$ and $0<T_I<T_O/2$. The corresponding limit shape is as usual constructed by harmonically extending tables \ref{tab:RhombicHoleOuter} and \ref{tab:RhombicHoleInner} to $\mathbb{A}$ and plotting $(x, y, h)$ for all $u\in\mathbb{A}$. See Figure \ref{fig:IrregHexRhombusLimitshape}.

\section{Changing the position of holes}\label{sec:ChangePositionHoles}

In the examples in Section \ref{sec:Examples}, hexagonal and rhombic holes have been positioned in the center of the domain $\Omega$, with the vertical height of the hole being equal to half of the total height of $\Omega$ extended to $\mathbb{R}^3$. This height is chosen because it corresponds to the uniform tiling of the domain $\Omega$; see Subsection \ref{subsec:ProofDoublyConnected}, specifically Theorem \ref{thm:freeHoleMinimizer1}. However, nothing forces us to consider only this hole position. We have the freedom to move the holes in two ways: vertically in $\mathbb{R}^3$, and laterally inside the outer hexagonal boundary. In practice, the antidiagonal symmetry is no longer present.

\subsection{Changing the vertical height of holes}\label{subsec:verticalHeightChange}

We impose a boundary condition on the inner boundary, specifically its vertical height in $\mathbb{R}^3$. First we note that every height is not achievable using our setup. When the vertical height change is sufficiently large, the amount of cusps in the inner arctic curve decreases, meaning that the inner arctic curve touches fewer frozen regions. To examine these limit shapes, one would need to modify the inner boundary condition table accordingly.

When examining simulations of a centered hexagonal hole (see Figure \ref{fig:SimIrregHexVertHeightChange}), we see that there should be some three-fold symmetry in the parameters controlling the height of the hole. We have to examine the rhombic hole as a separate example because of the degeneracy.

For the hexagonal hole, we take the setup from Subsection \ref{subsec:CentHexHole} and add the parameters $K_4, K_5, K_6\in\mathbb{R}$ to the parameterization according to Figure \ref{fig:HeightChangeSetup}. This modification is made to mimic the three-fold symmetry of Figure \ref{fig:SimIrregHexVertHeightChange}. One of these parameters is a free parameter that controls the vertical height of the hole; we choose $K_5$ for this purpose. Notice that these additions cancel out when calculating $\sum_j A_j$ and $\sum_j B_j$, guaranteeing that $\gamma(u)$ is elliptic. 

When making these modifications, we cannot use symmetry to conclude that $D_1=-1/2$, $D_2=1/2$, $D_3=-1/2$, and $D_4=1/2$. However, the diagonal points continue to satisfy $\gamma(D_j)=-1$ and the corresponding reduced parameterization condition. Additionally, we have $D_1=-D_2$ and $D_3=-D_4$ because of the diagonal symmetry along the line $y=x$. This results in additional equations that we use to find the unknown parameters: 4 new equations that compensate for 4 new unknown parameters. In total, we have 8 equations and 8 unknown parameters: $K_1, K_2, C_6, \tau, D_1, D_3, K_4, K_6$. The equations are shown in Table \ref{tab:HexHoleHeightChangeBoundaryconds}.

We can find the arctic curve $\partial\mathcal{L}$ by choosing $T_O, L_I, T_I$ to fix the domain $\Omega$ and $K_5$ to choose the height change. The relation between $K_5$ and the actual height change in $\mathbb{R}^3$ is non-trivial aside from the fact that positive $K_5$ corresponds to positive height change and vice-versa. We were unable to find a practical inversion of this relation.

\begin{figure}
\centering
\begin{minipage}{.4\textwidth}
  \centering
  \includegraphics[width=0.9\linewidth]{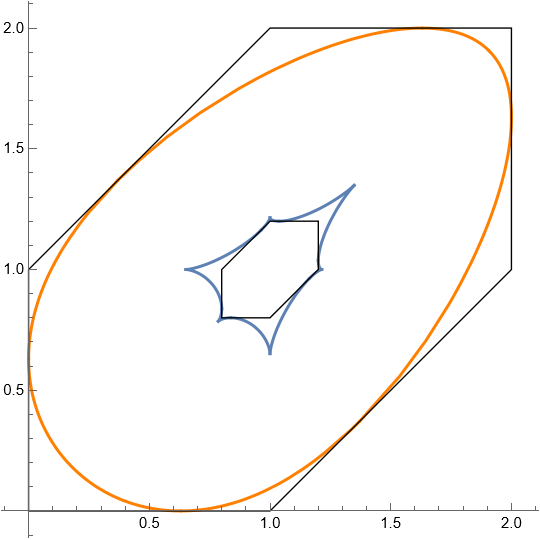}
\end{minipage}%
\begin{minipage}{.6\textwidth}
  \centering
  \includegraphics[width=0.9\linewidth]{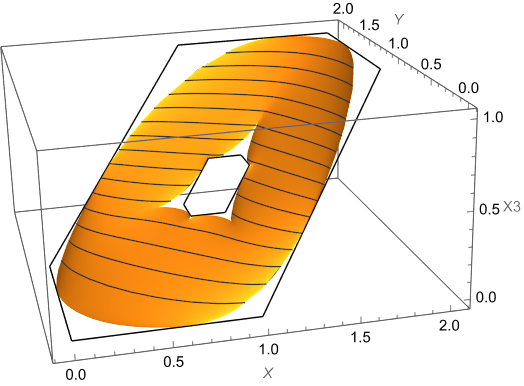}
\end{minipage}
\caption{Left: The arctic curve $\partial\mathcal{L}$ of a regular hexagon with a centered regular hexagonal hole whose vertical height has been decreased. Right: The corresponding height function in $\mathbb{R}^3$. The value $K_5=-0.08$ results in the vertical height change $r=-0.1093\ldots$. See Figure \ref{fig:SimIrregHexVertHeightChange} for a simulation.}
\label{fig:IrregHexHoleHeightChangeLimitshape}
\end{figure}

Let $r\in\mathbb{R}$ denote the vertical height change. The outer and inner boundary condition tables are exactly the same as in Subsection \ref{subsec:CentHexHole}, except that we add $r$ to $c(u)$ for the entire inner boundary table. To construct the limit shape in $\mathbb{R}^3$, we need to find the correct $r$ depending on our choice of $K_5$. We find $r$ by comparing the $c_u(u)$ obtained from the boundary condition table and the $c_u(u)$ obtained from the reduced parameterization in Equation (\ref{eq:cReducedParaFormula}). Of course, the two expressions should be equal in $\mathbb{A}$. Differentiation of the $c(u)$ from the boundary condition table shows that they differ by an additive constant that depends linearly on $r$. We compare the two versions of $c_u(u)$ at one point and solve for $r$, allowing us to construct the limit shape in $\mathbb{R}^3$ using the harmonic extensions of the tangent plane method. The result is shown in Figure \ref{fig:IrregHexHoleHeightChangeLimitshape}. Notice that this setup is a generalization of the one in Subsection \ref{subsec:CentHexHole}: If $K_5=0$, the parameters coincide exactly with that example.

For the rhombic hole, we have fewer facets, making $K_6$ redundant. The parameter $K_5$ is still the free parameter controlling the height change, resulting in fewer unknown parameters but also fewer equations. Our unknown parameters are $K_1, \tau, D_1, K_4$. The equations are shown in Table \ref{tab:RhombicHoleHeightChangeBoundaryconds}. The vertical height change $r$ is found using the same method as for the hexagonal hole. The boundary condition table is exactly the same as Subsection \ref{subsec:CentRhombicHole}, except that $r$ has been added to $c(u)$ in the inner boundary condition table. After finding $r$, we can construct the limit shape using the harmonic extensions of the tangent plane method. See Figure \ref{fig:IrregHexRhombusPositionLimitshape} for an example.

\subsection{Changing the position of holes along a diagonal}\label{subsec:horizontalHeightChange}

In the previous subsection, we were able to overcome the requirement of an antidiagonal symmetry line. This freedom allows us to move the entire hole to some other position, as long as the symmetry diagonal along the line $y=x$ is retained. The vertical height change $r$ is now defined as the vertical distance from the center of the hole to the plane $x_3=x/2+y/2-T_O/2$. This matches with Subsection \ref{subsec:verticalHeightChange}, since the center point $(1, 1, (2-T_O)/2)$ lies on this plane.

\begin{figure}
\centering
\begin{minipage}{.4\textwidth}
  \centering
  \includegraphics[width=0.9\linewidth]{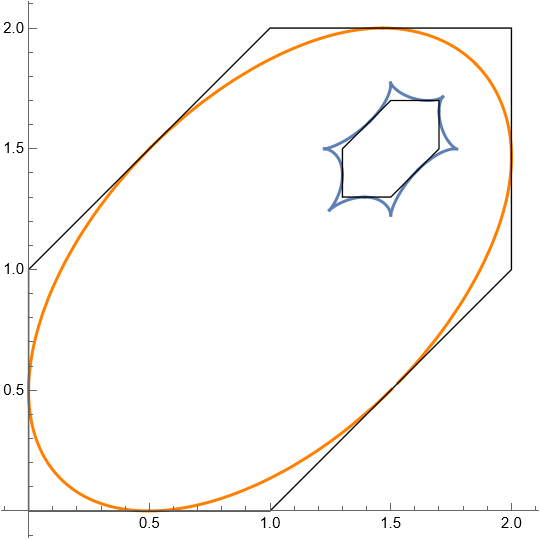}
\end{minipage}%
\begin{minipage}{.6\textwidth}
  \centering
  \includegraphics[width=0.9\linewidth]{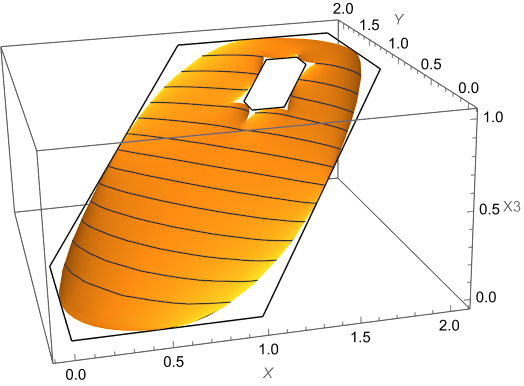}
\end{minipage}
\caption{Left: The arctic curve $\partial\mathcal{L}$ of a regular hexagon with a regular hexagonal hole which has been moved by the diagonal shift $d=1/2$. Right: The corresponding height function in $\mathbb{R}^3$. The value $K_5=0$ results in the vertical height change $r=-0.1674\ldots$, which ensures that the hole is inside the outer boundary.}
\label{fig:IrregHexHolePositionLimitshape1}
\end{figure}

Let $d\in\mathbb{R}$ denote the diagonal shift of the hole. We take the hexagonal hole from Subsection \ref{subsec:verticalHeightChange} (the rhombic hole is analogue) and modify the reduced parameterization conditions of Table \ref{tab:HexHoleHeightChangeBoundaryconds} by adding $d$ to the equations corresponding to $A_3, B_3, A_4, B_4$. The result is a hole that has been moved along the symmetry diagonal. See Figure \ref{fig:IrregHexHolePositionLimitshape1} for an example.

This construction is also compatible with different choices of $K_5$, which changes the vertical height of the hole in $\mathbb{R}^3$; see Figure \ref{fig:IrregHexHolePositionLimitshape2}. However, the values of $r$ no longer depend on $K_5$ in the same way as in Subsection \ref{subsec:verticalHeightChange}. The connection between $d$, $K_5$, and $r$ is not fully understood, but we suspect that for any reasonable $d$,the case $K_5=0$ produces the $r$ corresponding to the \textit{free hole minimizer} of $\Omega$; see Subsection \ref{subsec:ProofDoublyConnected}.

The final question is whether or not it is possible to generalize this para\-meteri\-zation to $A\times B\times C$-hexagons with $D\times E\times F$-hexagonal holes with arbitrary position. The symmetry diagonal is essential for the present work, barring us from considering both $A\times B\times C$-hexagons and arbitrary hole positions. We do not know of a practical procedure which finds the parameters in these more general cases.

\section{Proof of minimality}\label{sec:Minimality}

To prove that the height functions obtained through the tangent plane method are minimizers of variational problem (\ref{eq:VariationalProblem}), we follow the method presented in Section $9$ in \cite{ADPZdimermodels}. The \textit{class of admissible functions} is defined as
\begin{equation}
    \mathcal{A}_\mathcal{N}(\Omega, h_0)=\{u\in C^{0, 1}(\overline{\Omega}): \nabla u\in\mathcal{N} \text{ for a.e. } (x, y)\in\Omega, u=h_0 \text{ on }\partial\Omega\}.
\end{equation}
Here, $C^{0, 1}(\overline{\Omega})$ denotes the space of Lipschitz functions on $\overline{\Omega}$. The following theorem gives a set of sufficient conditions for $h$ to be a minimizer of variational problem (\ref{eq:VariationalProblem}).
\begin{theorem}[Proposition 9.1 in \cite{ADPZdimermodels}]\label{thm:minimality}
    The function $h\in\mathcal{A}_\mathcal{N}(\Omega, h_0)$ is a minimizer of \textnormal{(\ref{eq:VariationalProblem})} if there exists a vector field $\Phi\in L^1(\Omega, \mathbb{R}^2)$ such that $\Phi(x, y)\in\partial\sigma(\nabla h(x, y))$ for a.e. $(x, y)\in\Omega$ and $\mathrm{div}(\Phi)=0$ in $\Omega$, in the sense of distributions.
\end{theorem}

To apply Theorem \ref{thm:minimality}, we need to construct a divergence free vector field $\Phi\in L^1(\Omega, \mathbb{R}^2)$ with $\Phi(x, y)\in\partial\sigma(\nabla h(x, y))$ for almost every $(x, y)\in\Omega$. We again refer to Section 9 in \cite{ADPZdimermodels}, where sufficient conditions for such a vector field are presented. In short\footnote{The precise argument is technical and omitted for brevity.}, if $h$ has the \textit{frozen star ray property} and is piecewise affine in $\Omega\setminus\overline{\mathcal{L}}$ with $\nabla h$ being in a corner of $\mathcal{N}$, the following expression constitutes one such vector field:
\begin{equation}\label{eq:fieldExtension}
    \Phi(z)=\begin{cases}
        \nabla\sigma(\nabla h(x, y)), & \text{if } (x, y)\in\mathcal{L},\\[4pt]
        \nabla\sigma(\nabla h(x_0, y_0)), & \begin{aligned}
            & \text{if } (x, y) \text{ lies on the ray starting}\\[-4pt]
            & \text{from } (x_0, y_0), \text{ tangent to } \mathcal{L}.
        \end{aligned}
    \end{cases}
\end{equation}
If $(x, y)\in\mathcal{L}$, we simply assign to $\Phi(x, y)$ the value of the canonical mapping $(x, y)\mapsto\nabla\sigma(\nabla h(x, y))$, where $h$ solves the associated Euler-Lagrange equation $\mathrm{div}(\nabla\sigma(\nabla h))=0$. If $(x, y)$ is in a frozen region, we construct a ray inside that particular frozen facet from $(x_0, y_0)\in\partial\mathcal{L}$ to $(x, y)$ such that the ray is tangent to $\mathcal{L}$ at the point $(x_0, y_0)$. Then we assign the value $\nabla\sigma(\nabla h(x_0, y_0))$ to $\Phi(x, y)$. Since $h$ has the frozen star ray property, one such ray always exists. 

\subsection{Minimality for the double cusp example}\label{subsec:ProofDoubleCusp}

The height function $h$ obtained in Subsection \ref{subsec:DoubleCuspExample} does not satisfy the frozen star ray property, since the tangent rays in the double cusp facet intersect each other. We rectify this by dividing the double cusp facet into two regions along the symmetry diagonal and constructing a divergence-free vector field extension to each region separately. In turn, this complicates the proof of Proposition 9.1 in \cite{ADPZdimermodels}, which we modify accordingly and present in detail.

\begin{theorem}\label{thm:MainResult}
    The height function $h$ obtained through the tangent plane method in Section \textnormal{\ref{subsec:DoubleCuspExample}} is the minimizer of variational problem \textnormal{(\ref{eq:VariationalProblem})}.
\end{theorem}

\begin{proof}
Consider the height function $h\in\mathcal{A}(\Omega, h_0)$ obtained from the tangent plane method. In the double cusp facet where the frozen star ray property is not satisfied, there are regions where the field extension $\Phi$ would be double valued if applied exactly as in \cite{ADPZdimermodels}. Divide the double cusp facet along the diagonal line segment $\Gamma$ into two components, the left region $S_+$ and the right region $S_-$; see Figure \ref{fig:FieldExtension}. By symmetry, these are reflected copies of each other containing exactly one cusp. Notice that both $S_+$ and $S_-$ can be covered by non-intersecting tangent rays that extend from $\partial\mathcal{L}$ by starting from the respective cusp. Thus, $h$ has the frozen star ray property in $S_+$ and $S_-$ for rays that extend up to $\Gamma$.

\begin{figure}[tb]
    \centering
    \begin{tikzpicture}[scale=1.75]
    \usetikzlibrary{calc}
    \def\centerarc[#1](#2)(#3:#4:#5)% Syntax: [draw options] (center) (initial angle:final angle:radius)
    { \draw[#1] ($(#2)+({#5*cos(#3)},{#5*sin(#3)})$) arc (#3:#4:#5); }
        %Boundary
        \draw[ultra thick] (0.2,1.2)--(-1,0)--(0,0)--(0,-1)--(1.2,0.2);
        \draw (0.22,1) node {$\partial\Omega$};
        %Circle arcs
        \centerarc[MathematicaOrange,thick](-5,-5)(23.25:66.75:5.66) %center
        \centerarc[MathematicaOrange,thick](-1.87,2.12)(-115:-25:2.11) %top
        \centerarc[MathematicaOrange,thick](2.12,-1.87)(115:205:2.11) %bottom
        %dotted lines
        \draw[very thick,densely dashed] (-1,-1)--(0,0);
        \draw[thick,dotted] (-1.87,0)--(-1,0);
        \draw[thick,dotted] (0,-1.87)--(0,-1);
        %points x1y1 x2y2
        \draw (-2.2,-0.08) node {\textbullet};
        \draw (-2.16,-0.20) node[anchor=east] {$(x_1, y_1)$};
        \draw (-0.08,-2.2) node {\textbullet};
        \draw (-0.08,-2.2) node[anchor=east] {$(x_2, y_2)$};
        %tangent lines
        \draw[dashed] (-2.2,-0.075)--(-0.8,-0.8)--(-0.075,-2.2);
        %normal vector
        \draw (-0.8,-0.8) node {\textbullet};
        \draw (-0.8,-0.8+0.04) node[anchor=south] {$q$};
        \draw[->] (-0.8,-0.8)--(-0.5,-1.1);
        \draw (-0.55,-1) node[anchor=south] {$\hat{n}$};
        %Gamma, Phi
        \draw (-0.4,-0.4) node[anchor=south east] {$\Gamma$};
        \draw (-1.1,-0.2) node {$S_+$};
        \draw (-0.2,-1.1) node {$S_-$};
    \end{tikzpicture}
    \caption{A diagram of the double cusp facet and the quantities defined in order to construct the divergence-free field extension $\Phi$ and prove that $h$ is the minimizer of variational problem (\ref{eq:VariationalProblem}).}
    \label{fig:FieldExtension}
\end{figure}
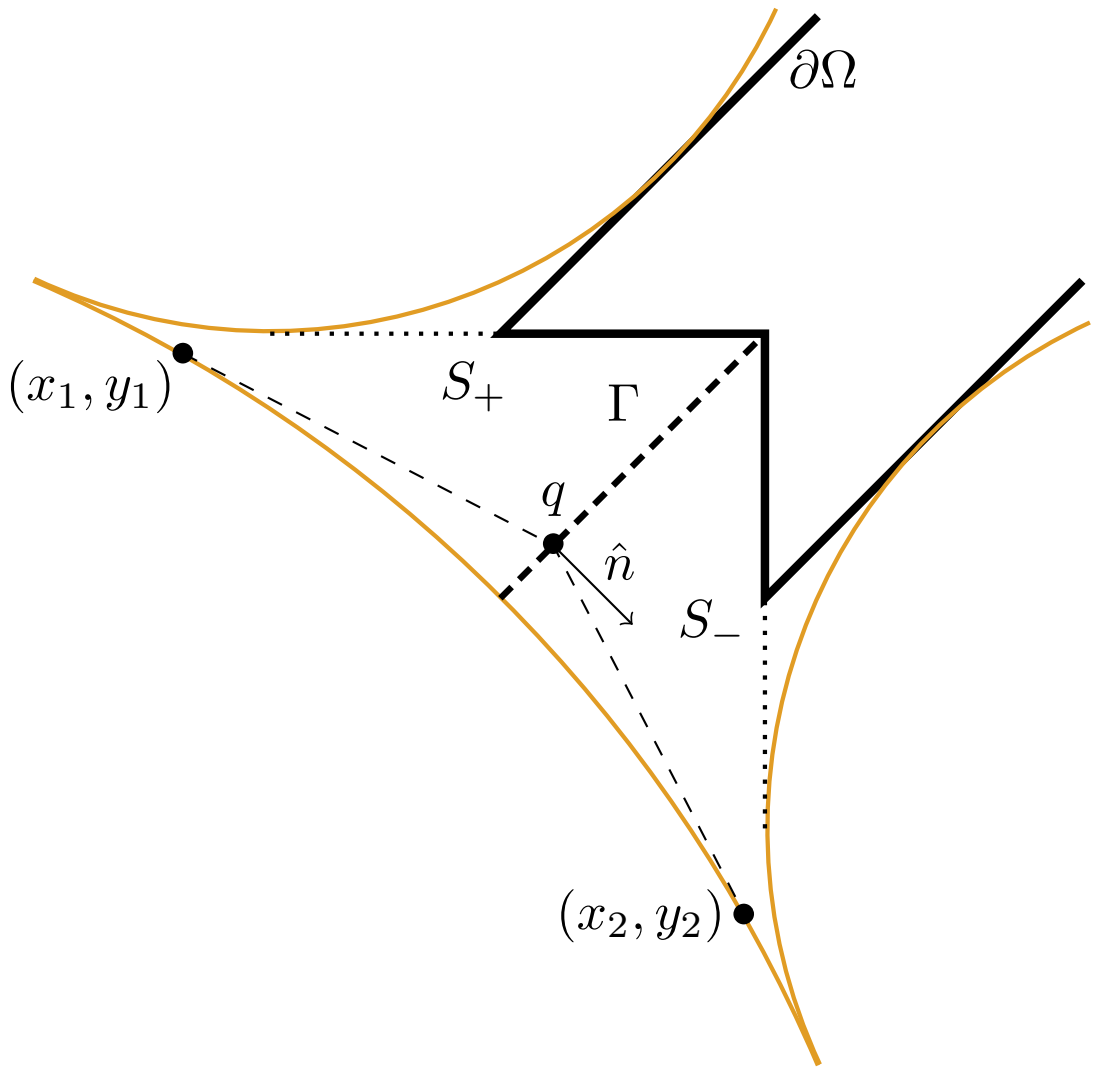

Consider a point $(x_1, y_1)\in\partial\mathcal{L}$ on the boundary of the liquid region. As we approach $(x_1, y_1)$ from inside $\mathcal{L}$, there is a unique limit
\begin{equation}
    \nabla h(x_1, y_1)=\lim_{(x, y)\to (x_1, y_1)}\nabla h(x, y)=p_1.
\end{equation}
Since $(x_1, y_1)\in\partial\mathcal{L}$, the point $p_1$ must lie on the boundary of the amoeba $\mathcal{A}$. We now define the field extension $\Phi_+:S_+\to\partial\mathcal{A}$. For $(x, y)$ located on the tangent ray that extends from $(x_1, y_1)$, we define
\begin{equation}
    \Phi_+(x, y):=\nabla\sigma(\nabla h(x_1, y_1)).
\end{equation}
This process is carried out for every point in $S_+$. Since these tangent rays cover $S_+$, the field $\Phi_+$ is well-defined in every point in $S_+$.

We follow the same procedure for $S_-$ and obtain the field extension $\Phi_-:S_-\to\partial\mathcal{A}$ defined by
\begin{equation}
    \Phi_-(x, y):=\nabla\sigma(\nabla h(x_2, y_2))
\end{equation}
for $(x, y)$ located on the ray tangent to $\partial\mathcal{L}$ at $(x_2, y_2)$. Combining $\Phi_+$ and $\Phi_-$ with the field extension of \cite{ADPZdimermodels} we get
\begin{equation}
    \Phi(x, y)=
    \begin{cases}
    \nabla\sigma(\nabla h(x, y)), & (x, y)\in\mathcal{L},\\
    \Phi_+(x, y), & (x, y)\in S_+,\\
    \Phi_-(x, y), & (x, y)\in S_-,\\
    \nabla\sigma(\nabla h(x_0, y_0)), & \begin{aligned}
            & (x, y)\in\Omega\setminus(\mathcal{L}\cup S_+\cup S_-)\text{ and $(x, y)$}\\[-4pt]
            & \text{lies on the ray starting from $(x_0, y_0)$}.
        \end{aligned}
    \end{cases}
\end{equation}

Individually, the field extensions $\Phi_+$ and $\Phi_-$ are constructed such that the proof of Theorem 9.3 in \cite{ADPZdimermodels} applies, and thus they are divergence free. However, Proposition 9.1 in \cite{ADPZdimermodels} does not apply as is because there may be issues with the approximation argument on the diagonal $\Gamma$. We know that in general $\Phi_+(x, y)$ and $\Phi_-(x, y)$ do not have the same values for $(x, y)\in\Gamma$, so there is a discontinuity line present.

Let $u\in\mathcal{A}(\Omega, h_0)$, $u\neq h$, be a candidate minimizer competing with $h$. We want to show that
\begin{equation}\label{eq:minimizerWTS}
    \int_\Omega\sigma(\nabla u(x, y))\,\mathrm{d}x\,\mathrm{d}y\geq\int_\Omega\sigma(\nabla h(x, y))\,\mathrm{d}x\,\mathrm{d}y,
\end{equation}
because then $h$ must be the minimizer by uniqueness. Since $\sigma$ is convex, we have
\begin{equation}\label{eq:sigmaConvexGateaux}
    \sigma(\nabla u(x, y))-\sigma(\nabla h(x, y))\geq d\sigma(\nabla h(x, y);\nabla u(x, y)-\nabla h(x, y)),
\end{equation}
where $d$ denotes the Gâteaux derivative of $\sigma$. In turn, the Gâteaux derivative satisfies
\begin{equation}\label{eq:GateauxProperty2}
    d\sigma(\nabla h(x, y); \nabla u(x, y)-\nabla h(x, y))\geq \langle\Phi(x, y), \nabla u(x, y)-\nabla h(x, y)\rangle,
\end{equation}
where $\langle\cdot, \cdot\rangle$ denotes the standard Euclidean inner product in $\mathbb{R}^2$. Inequalities (\ref{eq:sigmaConvexGateaux}) and (\ref{eq:GateauxProperty2}) imply that
\begin{equation}\label{eq:setupForDivThm}
    \int_\Omega\sigma(\nabla u(x, y))-\sigma(\nabla h(x, y))\,\mathrm{d}x\,\mathrm{d}y
    \geq\int_\Omega \langle\Phi(x, y), \nabla u(x, y)-\nabla h(x, y)\rangle\,\mathrm{d}x\,\mathrm{d}y.
\end{equation}

To continue, recall the product rule for divergence (see e.g. \cite{EvansPDE}). If $u$ is a scalar-valued function and $V$ is a vector field, then
\begin{equation}\label{eq:divProductRule}
    \mathrm{div}(uV)=u\,\mathrm{div}(V)+\langle\nabla u, V\rangle.
\end{equation}
The divergence theorem states that for a compact set $\Omega$ with piecewise smooth boundary, and $V$ a continuously differentiable vector field,
\begin{equation}
    \int_\Omega\mathrm{div}(V)\,\mathrm{d}\Omega=\int_{\partial\Omega}\langle V, \hat{n}\rangle\,\mathrm{d}S,
\end{equation}
where $\hat{n}$ is an outward unit normal vector and $\mathrm{d}S$ is the standard measure on $\partial\Omega$ (see e.g. \cite{EvansPDE}). We would like to integrate the right-hand side of Inequality (\ref{eq:setupForDivThm}) by parts and then apply the divergence theorem, but our vector field $\Phi$ is not continuously differentiable over $\Gamma$. To remedy this, we instead integrate over three distinct regions: $S_+, S_-$, and $T:=\Omega\setminus(S_+\cup S_-)$. In each of these regions, $\Phi$ is continuously differentiable, so we can apply the divergence theorem to all of them. Combining the result, each component of $\partial\Omega$ is counted once with the expected outward normal vector. The boundaries between the regions are counted twice. Between $T, S_+$ and $T, S_-$ the normal vectors are opposite and the limiting values of $\Phi$ are equal, so the contribution is equal to $0$. Between $S_+, S_-$ (i.e. on $\Gamma$) the normal vectors are opposite, but the limiting values of $\Phi$ are not equal. The contribution from this boundary component is
\begin{equation}
    \int_\Gamma (u-h)\langle\Phi_+-\Phi_-, \hat{n}\rangle\,\mathrm{d}S,
\end{equation}
where $\hat{n}$ is the outward normal from $S_+$; see Figure \ref{fig:FieldExtension}.

Now we are ready to integrate the right-hand side of Inequality (\ref{eq:setupForDivThm}) by parts using Identity (\ref{eq:divProductRule}) and then apply the divergence theorem. We get
\begin{align*}
    &\int_\Omega\langle\Phi(x, y), \nabla u(x, y)-\nabla h(x, y)\rangle\,\mathrm{d}x\,\mathrm{d}y\\
    %=&\int_{T\cup S_+\cup S_-}\langle\Phi(x, y), \nabla u(x, y)-\nabla h(x, y)\rangle\,\mathrm{d}x\,\mathrm{d}y\\
    =&\int_{T\cup S_+\cup S_-}\langle\Phi, \nabla u-\nabla h\rangle\,\mathrm{d}x\,\mathrm{d}y\\
    =&\int_{T\cup S_+\cup S_-} \mathrm{div}((u-h)\Phi)\,\mathrm{d}x\,\mathrm{d}y-\int_{T\cup S_+\cup S_-}(u-h)\,\mathrm{div}(\Phi)\,\mathrm{d}x\,\mathrm{d}y\\
    =&\int_{\partial\Omega}(u-h)\langle\Phi, \hat{n}\rangle\,\mathrm{d}S+\int_\Gamma (u-h)\langle\Phi_+-\Phi_-, \hat{n}\rangle\,\mathrm{d}S\\
    &\quad-\int_\Omega(u-h)\,\mathrm{div}(\Phi)\,\mathrm{d}x\,\mathrm{d}y.
\end{align*}
Since both $u$ and $h$ are admissible, they have the same values on $\partial\Omega$, making the first integral equal to $0$. Furthermore, by construction, $\mathrm{div}(\Phi)=0$ inside $\Omega$, making the third integral equal to $0$. Thus,
\begin{equation}\label{eq:integralAfterDivergence}
    \int_\Omega\langle\Phi(x, y), \nabla u(x, y)-\nabla h(x, y)\rangle\,\mathrm{d}x\,\mathrm{d}y=\int_\Gamma (u-h)\langle\Phi_+-\Phi_-, \hat{n}\rangle\,\mathrm{d}S.
\end{equation}

We need to show that Integral (\ref{eq:integralAfterDivergence}) is greater than or equal to $0$. For $(x, y)\in\Gamma$, $h(x, y)$ is constant. In fact, $h$ attains the maximum possible value $1/12$ imposed by the boundary conditions $h_0$. The candidate minimizer $u$ cannot exceed this value on $\Gamma$, because it is admissible. Therefore, $u-h\leq0$ on $\Gamma$. 

Consider a point $q\in\Gamma$ as in Figure \ref{fig:FieldExtension}. Then $\Phi_+(q)=\nabla\sigma(\nabla h(x_1, y_1))$ and $\Phi_-(q)=\nabla\sigma(\nabla h(x_2, y_2))$, where $(x_1, y_1)$ and $(x_2, y_2)$ are reflected points along the diagonal $\Gamma$. The reflection implies that the slope of the tangent lines through $(x_1, y_1)$ and $(x_2, y_2)$ are inverses of each other. Furthermore, the map $(x, y)\mapsto\nabla\sigma(\nabla h(x, y))$ preserves the slope of tangent lines of $\partial\mathcal{L}$ on $\partial\mathcal{A}$. This follows from Proposition 3.3 and Equation (9.3) in \cite{ADPZdimermodels}: Consider the point $(x_0, y_0)\in\partial\mathcal{L}$. On the one hand, $p-p_0$ is an outer normal to the subdifferential $\partial\sigma(p_0)$ at the point $\widehat{\nabla}\sigma(p_0; p-p_0)$, and on the other hand, $\Phi(x_0, y_0)=\widehat{\nabla}\sigma(p_0; p-p_0)$ where $p$ is chosen such that $\nu\parallel p-p_0$. Since $\nu$ is normal to $\partial\mathcal{L}$ at $(x_0, y_0)$, and $p-p_0$ is normal to $\partial\mathcal{A}$ at $\Phi(x_0, y_0)$, the corresponding tangent lines must be parallel and thus the slope of the tangent lines is preserved.

The amoeba $\mathcal{A}$ exhibits the same diagonal symmetry as the domain $\Omega$. Indeed, our choice of Newton polygon $\mathcal{N}$ is symmetric along the diagonal, and this diagonal symmetry is in turn carried over to the gradient $\nabla\sigma$, the height function $h$, and the field extension $\Phi$. Thus, for $(x_1, y_1), (x_2, y_2)\in\partial\mathcal{L}$ as in Figure \ref{fig:FieldExtension}, the corresponding points $\Phi(x_1, y_1), \Phi(x_2, y_2)\in\partial\mathcal{A}$ must be reflections of each other through the symmetry diagonal.

Since the map $(x, y)\mapsto\nabla\sigma(\nabla h(x, y))$ preserves the slope of tangent lines of $\partial\mathcal{L}$ on $\partial\mathcal{A}$, and $\mathcal{A}$ has a symmetry diagonal, the vector $\Phi_+(q)-\Phi_-(q)$ will have the opposite direction of $\hat{n}$. The only exception is the intersection point between $\Gamma$ and $\partial\mathcal{L}$, where $\Phi_+(x, y)-\Phi_-(x, y)=0$.  All in all, we have $\langle\Phi_+(q)-\Phi_-(q), \hat{n}\rangle\leq0$ for all $q\in\Gamma$. We conclude that
\begin{equation}
    \int_\Gamma (u-h)\langle\Phi_+-\Phi_-, \hat{n}\rangle\,\mathrm{d}S\geq0,
\end{equation}
and therefore Inequality (\ref{eq:minimizerWTS}) holds, which implies that $h$ is the minimizer of variational problem (\ref{eq:VariationalProblem}).
\end{proof}

\subsection{Minimality for doubly connected domains}\label{subsec:ProofDoublyConnected}
The minimizers of variational problem (\ref{eq:VariationalProblem}) have boundary conditions $h|_{\partial\Omega}=h_0$. In this subsection, it will be convenient to distinguish between the outer and inner boundary, $\Gamma_{\mathrm{out}}$ and $\Gamma_{\mathrm{in}}$, and the corresponding boundary conditions which we denote by $h_{\mathrm{out}}$ and $h_{\mathrm{in}}$, respectively. 

The height functions obtained in sections \ref{sec:Examples} and \ref{sec:ChangePositionHoles} satisfy the frozen star ray property. We also recall that the height functions are piecewise affine in the frozen regions, where $\nabla h$ lies in a corner of $\mathcal{N}$. Consequently, we may apply Theorem \ref{thm:minimality} using the vector field given by (\ref{eq:fieldExtension}) and conclude that every height function in sections \ref{sec:Examples} and \ref{sec:ChangePositionHoles} are indeed minimizers of variational problem (\ref{eq:VariationalProblem}) with appropriate $h_0$.

Consider a uniformly random tiling of a regular hexagon with a regular hexagonal hole, such as in Figure \ref{fig:SimRegHex}. In the scaling limit, the hexagonal hole gives rise to a particular inner boundary condition $h^*_{\mathrm{in}}$ which we call the \textit{free height}. Notice that this situation is not the same as in Subsection \ref{subsec:CentHexHole}, where we manually choose both $h_{\mathrm{out}}$ and $h_{\mathrm{in}}$. Instead, the free height $h^*_{\mathrm{in}}$ only depends on the two-dimensional domain $\Omega$, and is uniquely determined once $\Omega$ is fixed. This distinction allows us to identify two types of minimization problems, as discussed in Lecture 24 in \cite{GorinLecturesLozengeBook}. 
\begin{description}
    \item[Fixed hole minimizer.] We choose some boundary conditions $h_{\mathrm{out}}$ and $h_{\mathrm{in}}$ on both $\Gamma_{\mathrm{out}}$ and $\Gamma_{\mathrm{in}}$ and look for a minimizer of variational problem (\ref{eq:VariationalProblem}) that satisfies these boundary conditions. This corresponds to a tiling of $\Omega$ chosen uniformly at random among all tilings that satisfy $h|_{\Gamma_\mathrm{out}}=h_{\mathrm{out}}$ and $h|_{\Gamma_\mathrm{in}}=h_{\mathrm{in}}$. In other words,
    \begin{equation}\label{eq:VariationalProblem3}
        \min_{h}\int_\Omega \sigma(\nabla h(x, y))\,\mathrm{d}x\,\mathrm{d}y, \quad h|_{\Gamma_\mathrm{out}}=h_{\mathrm{out}}, h|_{\Gamma_\mathrm{in}}=h_{\mathrm{in}}.
    \end{equation}
    
    \item[Free hole minimizer.] Instead of choosing $h_{\mathrm{in}}$, we minimize over all possible $h_{\mathrm{in}}$ on $\Gamma_{\mathrm{in}}$. The resulting minimizer has the free height $h^*_{\mathrm{in}}$ as inner boundary condition. This corresponds to a tiling of $\Omega$ chosen uniformly at random among all tilings that satisfy $h|_{\Gamma_\mathrm{out}}=h_{\mathrm{out}}$. When mentioning a uniform tiling of $\Omega$, we usually refer to this situation. Written explicitly,
    \begin{equation}
        \min_{h_{\mathrm{in}}}\,\min_{\{h:h|_{\Gamma_\mathrm{in}}=h_{\mathrm{in}}\}}
        \int_\Omega \sigma(\nabla h(x, y))\,\mathrm{d}x\,\mathrm{d}y, \quad h|_{\Gamma_\mathrm{out}}=h_{\mathrm{out}}.
    \end{equation}
\end{description}

These two types have distinctly different fluctuations. For fixed holes, the fluctuations are described by a Gaussian free field on the liquid region. For free holes, the height of the hole is itself described by a discrete random variable, which asymptotically follows a discrete Gaussian distribution. The fluctuations are then described by a Gaussian free field plus an independent harmonic function scaled by the discrete Gaussian random variable; see \cite{GorinLecturesLozengeBook} for details.

In sections \ref{sec:Examples} and \ref{sec:ChangePositionHoles}, we pick the inner boundary conditions $h_{\mathrm{in}}$ as we see fit. Consequently, the minimizing height functions of those sections are fixed hole minimizers. However, if we manage to choose $h_{\mathrm{in}}=h^*_{\mathrm{in}}$, we obtain the unique free hole minimizer determined by $\Omega$. In general, finding the correct $h^*_{\mathrm{in}}$ is a non-trivial problem, but it is feasible in some special cases.

\begin{theorem}\label{thm:freeHoleMinimizer1}
    The minimizing height functions obtained in subsections \textnormal{\ref{subsec:CentHexHole}}, and \textnormal{\ref{subsec:CentRhombicHole}} satisfy $h|_{\Gamma_{\mathrm{in}}}=h^*_{\mathrm{in}}$, and are therefore free hole minimizers.
\end{theorem}

\begin{proof}
The uniform tiling is invariant under the symmetries of the domain $\Omega$. There are several symmetries present in the relevant domains, but the critical one is rotation by 180 degrees. For this symmetry to hold when extending $\Omega$ to $\mathbb{R}^3$, the hole must be centered and the vertical hole height must be equal to half of the total height of $\Omega$. These properties are present in all relevant minimizing height functions, making them free hole minimizers.
\end{proof}

If the hole is centered but moved vertically as in Subsection \ref{subsec:verticalHeightChange}, then it is not a free hole minimizer. If the hole is moved along a diagonal as in Subsection \ref{subsec:horizontalHeightChange}, the proof of Theorem \ref{thm:freeHoleMinimizer1} does not apply, since the domain $\Omega$ is no longer invariant under rotation by 180 degrees. The only remaining symmetry in this case is diagonal reflection, which is not enough to find free height $h^*_{\mathrm{in}}$. It is unclear how to find the correct $h^*_{\mathrm{in}}$ without calculating (\ref{eq:VariationalProblem3}) for different inner boundary conditions $h_{\mathrm{in}}$ and search for the unique $h_{\mathrm{in}}$ that minimizes the integral.

As mentioned in Subsection \ref{subsec:horizontalHeightChange}, when we move the hole along a diagonal, the reduced parameterization adjusts the vertical height of the hole. This happens even if the parameter $K_5$, which controls the vertical height in Subsection \ref{subsec:verticalHeightChange}, is equal to 0. When examining the height functions of different hole positions when $K_5=0$, the inner boundary conditions seem to be close to the free height $h^*_{\mathrm{in}}$. We suspect that it is exactly the free height, but currently have no practical way of verifying this. See Figure \ref{fig:IrregHexHolePositionLimitshape1} for one such example.

\vspace{12pt}
\noindent\textbf{Acknowledgments.} We thank István Prause for extensive discussions on lozenge tilings, limit shapes, the tangent plane method, as well as hints on the reduced parameterization and comments on the manuscript. We thank Nikolai Kuchumov for discussions on elliptic functions and limit shapes on doubly connected domains. Finally, we thank Leonid Petrov for developing the \textit{Ultimate Lozenge Tiling Generator} \cite{PetrovUltimateLoz}, which has been used considerably when preparing and writing this article.

\vspace{12pt}
\noindent\textbf{Financial acknowledgment.} The author was supported by the Research Council of Finland, grant 365297.

\vspace{12pt}
\noindent\textbf{Data Availability.} The Mathematica code used to produce the doubly connected limit shapes is available on the author's \href{https://github.com/mattiaserikssoncontact/Doubly-connected-lozenges}{GitHub}.

%\bibliographystyle{plain} % We choose the "plain" reference style
%\bibliography{DCLHrefs} % Entries are in the DCLHrefs.bib file

\newpage
\appendix

\section{Appendix: Figures}\label{app:figures}

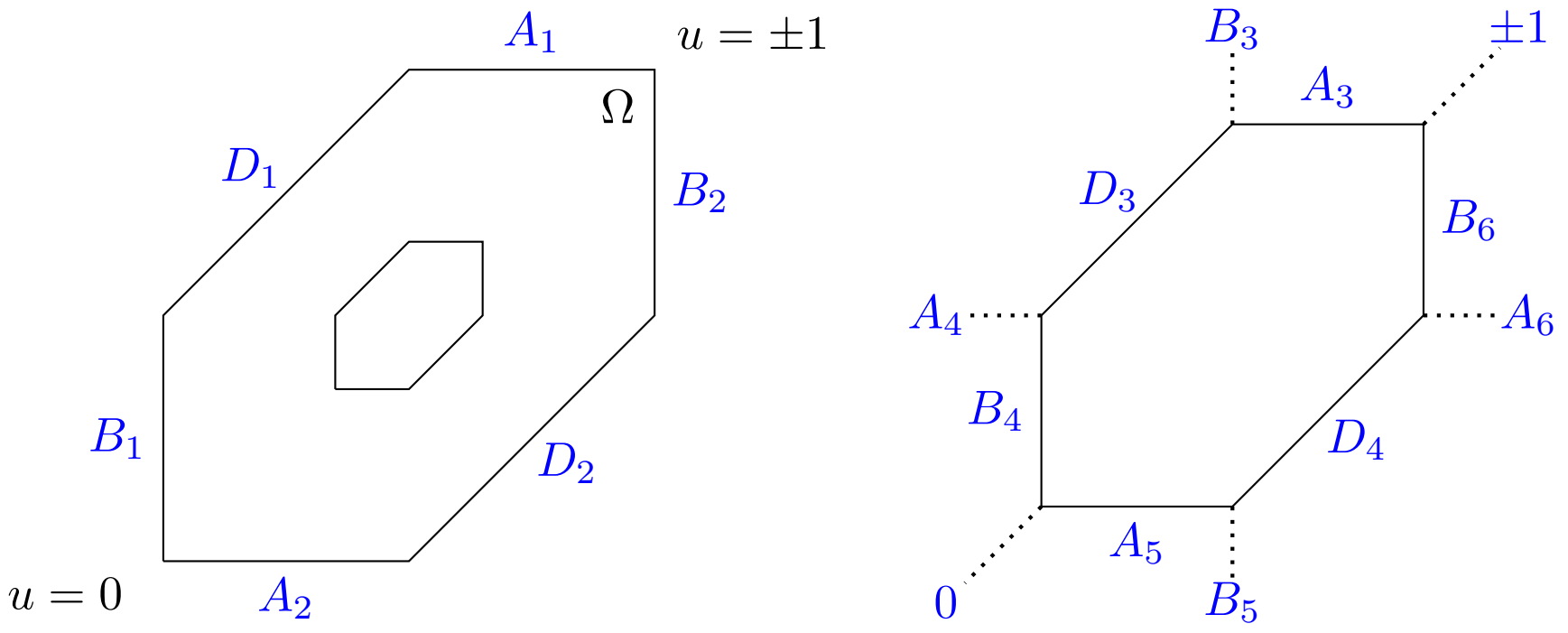
\begin{figure}[h]
\centering
\begin{minipage}{.5\textwidth}
  \centering
  \begin{tikzpicture}[scale=1.8]
        %hexagon
        \draw (0,0)--(1,0)--(2,1)--(2,2)--(1,2)--(0,1)--(0,0);
        %inner hexagon
        \draw (0.7,0.7)--(1,0.7)--(1.3,1)--(1.3,1.3)--(1,1.3)--(0.7,1)--(0.7,0.7);
        %coordinates
        \draw (-0.4,0) node[anchor=north] {$u=0$};
        \draw (1.4,0) node[anchor=north] {};
        \draw (2,1) node[anchor=west] {};
        \draw (2.4,2) node[anchor=south] {$u=\pm1$};
        \draw (0.6,2) node[anchor=south] {};
        \draw (0,1) node[anchor=east] {};
        %arrow
        %\draw [->] (2.1,1.5)--(2.1,1.8);
        %z
        \draw[color=blue] (0.5,0) node[anchor=north] {$A_2$};
        \draw[color=blue] (1.45,0.4) node[anchor=west] {$D_2$};
        \draw[color=blue] (2,1.5) node[anchor=west] {$B_2$};
        \draw[color=blue] (1.5,2) node[anchor=south] {$A_1$};
        \draw[color=blue] (0.55,1.6) node[anchor=east] {$D_1$};
        \draw[color=blue] (0,0.5) node[anchor=east] {$B_1$};
        %Omega
        \draw (1.85,1.85) node {$\Omega$};
    \end{tikzpicture}
\end{minipage}%
\begin{minipage}{.5\textwidth}
  \centering
  \begin{tikzpicture}[scale=1.4]
        %hexagon
        \draw (0,0)--(1,0)--(2,1)--(2,2)--(1,2)--(0,1)--(0,0);
        %coordinates
        %\draw (0,0) node[anchor=north] {$(0, 0, 0)$};
        %\draw (1,0) node[anchor=north] {$(1, 0, 0)$};
        %\draw (2,1) node[anchor=west] {$(2, 1, 1)$};
        %\draw (2,2) node[anchor=south] {$(2, 2, 1)$};
        %\draw (1,2) node[anchor=south] {$(1, 2, 1)$};
        %\draw (0,1) node[anchor=east] {$(0, 1, 0)$};
        %arrow
        %\draw [->] (2.1,1.5)--(2.1,1.8);
        %u
        \draw[color=blue] (2.5,2.5) node {$\pm1$};
        \draw[color=blue] (1.5,2.0) node[anchor=south] {$A_3$};
        \draw[color=blue] (1,2.5) node {$B_3$};
        \draw[color=blue] (0.35,1.65) node {$D_3$};
        \draw[color=blue] (-0.55,1) node {$A_4$};
        \draw[color=blue] (0,0.5) node[anchor=east] {$B_4$};
        \draw[color=blue] (-0.5,-0.5) node {$0$};
        \draw[color=blue] (0.5,0.0) node[anchor=north] {$A_5$};
        \draw[color=blue] (1,-0.5) node {$B_5$};
        \draw[color=blue] (1.65,0.35) node {$D_4$};
        \draw[color=blue] (2.55,1) node {$A_6$};
        \draw[color=blue] (2,1.5) node[anchor=west] {$B_6$};
        %Dotted lines
        \draw[dotted,thick] (0,0)--(-0.4,-0.4);
        \draw[dotted,thick] (1,0)--(1,-0.4);
        \draw[dotted,thick] (2,1)--(2.4,1);
        \draw[dotted,thick] (2,2)--(2.4,2.4);
        \draw[dotted,thick] (1,2)--(1,2.4);
        \draw[dotted,thick] (0,1)--(-0.4,1);
    \end{tikzpicture}
\end{minipage}
\caption{The parameters $A_j, B_j, D_j$ on a hexagon with a centered hexagonal hole. The points in blue indicate a shift of frozen facets. The parameter $\tau$ is removed from the inner boundary for improved readability. See Subsection \ref{subsec:CentHexHole}.}
\label{fig:RegHexHoleSetup}
\end{figure} 

\vspace{60pt}

\begin{figure}[h]
\centering
\begin{minipage}{.5\textwidth}
  \centering
  \begin{tikzpicture}[scale=1.8]
        %hexagon
        \draw (0,0)--(1,0)--(2,1)--(2,2)--(1,2)--(0,1)--(0,0);
        %inner hexagon
        \draw (0.7,0.7)--(1,0.7)--(1.3,1)--(1.3,1.3)--(1,1.3)--(0.7,1)--(0.7,0.7);
        %coordinates
        \draw (-0.4,0) node[anchor=north] {$u=0$};
        \draw (1.4,0) node[anchor=north] {};
        \draw (2,1) node[anchor=west] {};
        \draw (2.4,2) node[anchor=south] {$u=\pm1$};
        \draw (0.6,2) node[anchor=south] {};
        \draw (0,1) node[anchor=east] {};
        %arrow
        %\draw [->] (2.1,1.5)--(2.1,1.8);
        %z
        \draw[color=blue] (0.5,0) node[anchor=north] {$K_1$};
        \draw[color=blue] (1.45,0.4) node[anchor=west] {$D_2$};
        \draw[color=blue] (2,1.5) node[anchor=west] {$1-K_1$};
        \draw[color=blue] (1.5,2) node[anchor=south] {$-1+K_1$};
        \draw[color=blue] (0.55,1.6) node[anchor=east] {$-D_2$};
        \draw[color=blue] (0,0.5) node[anchor=east] {$-K_1$};
        %Omega
        \draw (1.85,1.85) node {$\Omega$};
    \end{tikzpicture}
\end{minipage}%
\begin{minipage}{.46\textwidth}
  \centering
  \begin{tikzpicture}[scale=1.4]
        %hexagon
        \draw (0,0)--(1,0)--(2,1)--(2,2)--(1,2)--(0,1)--(0,0);
        %coordinates
        %\draw (0,0) node[anchor=north] {$(0, 0, 0)$};
        %\draw (1,0) node[anchor=north] {$(1, 0, 0)$};
        %\draw (2,1) node[anchor=west] {$(2, 1, 1)$};
        %\draw (2,2) node[anchor=south] {$(2, 2, 1)$};
        %\draw (1,2) node[anchor=south] {$(1, 2, 1)$};
        %\draw (0,1) node[anchor=east] {$(0, 1, 0)$};
        %arrow
        %\draw [->] (2.1,1.5)--(2.1,1.8);
        %u
        \draw[color=blue] (2.5,2.5) node {$\pm1$};
        \draw[color=blue] (1.5,2.0) node[anchor=south] {$-1+K_2$};
        \draw[color=blue] (1,2.6) node {$-1+K_3$};
        \draw[color=blue] (0.25,1.65) node {$-D_4$};
        \draw[color=blue] (-0.7,1) node {$-K_3$};
        \draw[color=blue] (0,0.5) node[anchor=east] {$-K_2$};
        \draw[color=blue] (-0.5,-0.5) node {$0$};
        \draw[color=blue] (0.5,0.0) node[anchor=north] {$K_2$};
        \draw[color=blue] (1,-0.6) node {$K_3$};
        \draw[color=blue] (1.65,0.35) node {$D_4$};
        \draw[color=blue] (2.8,1) node {$1-K_3$};
        \draw[color=blue] (2,1.5) node[anchor=west] {$1-K_2$};
        %Dotted lines
        \draw[dotted,thick] (0,0)--(-0.4,-0.4);
        \draw[dotted,thick] (1,0)--(1,-0.4);
        \draw[dotted,thick] (2,1)--(2.4,1);
        \draw[dotted,thick] (2,2)--(2.4,2.4);
        \draw[dotted,thick] (1,2)--(1,2.4);
        \draw[dotted,thick] (0,1)--(-0.4,1);
    \end{tikzpicture}
\end{minipage}
\caption{The boundary of a hexagon with a centered hexagonal hole with parameters $A_j, B_j$ substituted with $K_j$ according to symmetry. The ellipticity of $\gamma$ gives $K_3=K_1+K_2$. The parameter $\tau$ is removed from the inner boundary for improved readability. See Subsection \ref{subsec:CentHexHole}.}
\label{fig:RegHexHoleSetup2}
\end{figure}
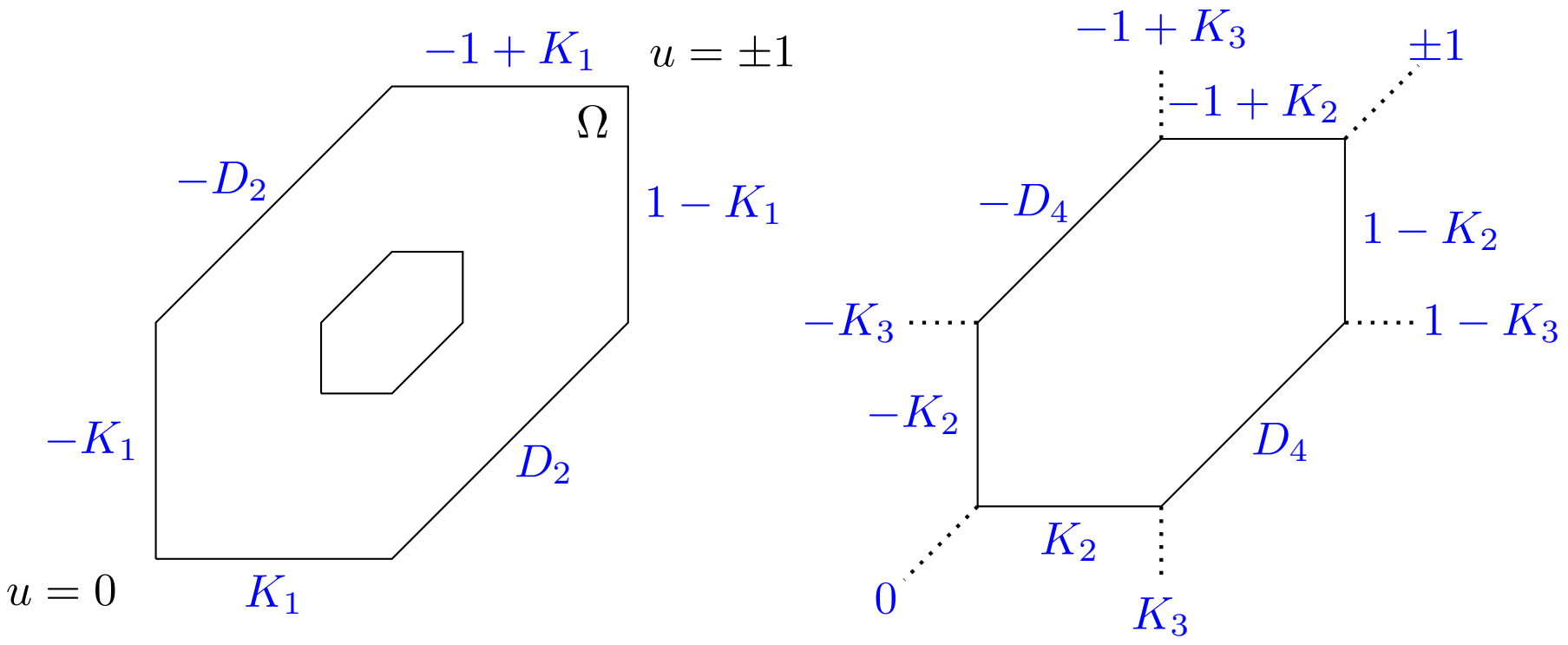

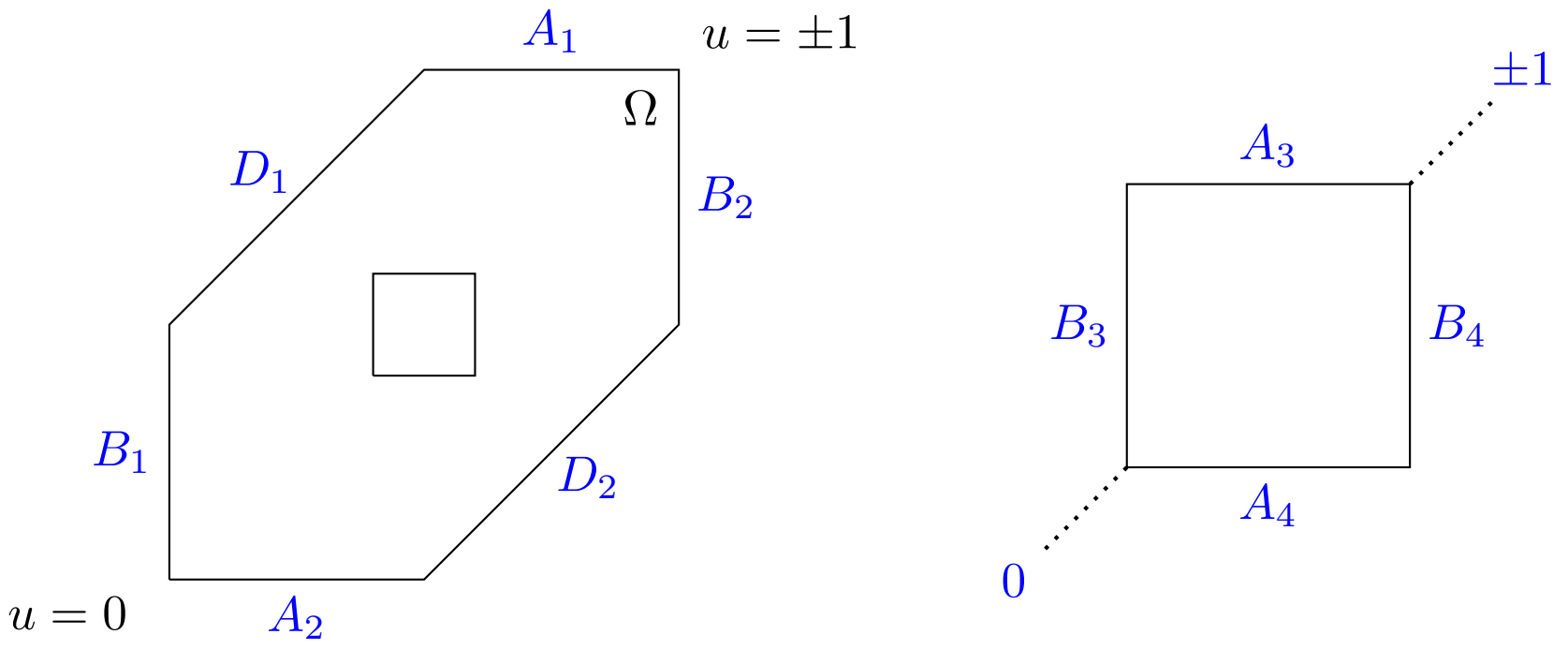
\begin{figure}
\centering
\begin{minipage}{.5\textwidth}
  \centering
  \begin{tikzpicture}[scale=1.8]
        %hexagon
        \draw (0,0)--(1,0)--(2,1)--(2,2)--(1,2)--(0,1)--(0,0);
        %rhombus
        \draw (0.8,0.8)--(1.2,0.8)--(1.2,1.2)--(0.8,1.2)--(0.8,0.8);
        %coordinates
        \draw (-0.4,0) node[anchor=north] {$u=0$};
        \draw (1.4,0) node[anchor=north] {};
        \draw (2,1) node[anchor=west] {};
        \draw (2.4,2) node[anchor=south] {$u=\pm1$};
        \draw (0.6,2) node[anchor=south] {};
        \draw (0,1) node[anchor=east] {};
        %arrow
        %\draw [->] (2.1,1.5)--(2.1,1.8);
        %z
        \draw[color=blue] (0.5,0) node[anchor=north] {$A_2$};
        \draw[color=blue] (1.45,0.4) node[anchor=west] {$D_2$};
        \draw[color=blue] (2,1.5) node[anchor=west] {$B_2$};
        \draw[color=blue] (1.5,2) node[anchor=south] {$A_1$};
        \draw[color=blue] (0.55,1.6) node[anchor=east] {$D_1$};
        \draw[color=blue] (0,0.5) node[anchor=east] {$B_1$};
        %Omega
        \draw (1.85,1.85) node {$\Omega$};
    \end{tikzpicture}
\end{minipage}%
\begin{minipage}{.5\textwidth}
  \centering
  \begin{tikzpicture}[scale=2]
        %rhombus
        \draw (0,0)--(1,0)--(1,1)--(0,1)--(0,0);
        %coordinates
        %\draw (0,0) node[anchor=north] {$(0, 0, 0)$};
        %\draw (1,0) node[anchor=north] {$(1, 0, 0)$};
        %\draw (2,1) node[anchor=west] {$(2, 1, 1)$};
        %\draw (2,2) node[anchor=south] {$(2, 2, 1)$};
        %\draw (1,2) node[anchor=south] {$(1, 2, 1)$};
        %\draw (0,1) node[anchor=east] {$(0, 1, 0)$};
        %arrow
        %\draw [->] (2.1,1.5)--(2.1,1.8);
        %u
        \draw[color=blue] (1.4,1.4) node {$\pm1$};
        \draw[color=blue] (0.5,1.0) node[anchor=south] {$A_3$};
        \draw[color=blue] (0,0.5) node[anchor=east] {$B_3$};
        \draw[color=blue] (-0.4,-0.4) node {$0$};
        \draw[color=blue] (0.5,0.0) node[anchor=north] {$A_4$};
        \draw[color=blue] (1,0.5) node[anchor=west] {$B_4$};
        %Dotted lines
        \draw[dotted,thick] (0,0)--(-0.3,-0.3);
        \draw[dotted,thick] (1,1)--(1.3,1.3);
    \end{tikzpicture}
\end{minipage}
\caption{The boundary of a hexagon with a centered rhombic hole. The points in blue indicate a shift of frozen facets. The parameter $\tau$ is removed from the inner boundary for improved readability. See Figure \ref{fig:SimIrregHex} for a simulation. See Subsection \ref{subsec:CentRhombicHole}.}
\label{fig:RhombicHoleSetup}
\end{figure}

\begin{figure}
\centering
\begin{minipage}{.5\textwidth}
  \centering
  \begin{tikzpicture}[scale=1.8]
        %hexagon
        \draw (0,0)--(1,0)--(2,1)--(2,2)--(1,2)--(0,1)--(0,0);
        %rhombus
        \draw (0.8,0.8)--(1.2,0.8)--(1.2,1.2)--(0.8,1.2)--(0.8,0.8);
        %coordinates
        \draw (-0.4,0) node[anchor=north] {$u=0$};
        \draw (1.4,0) node[anchor=north] {};
        \draw (2,1) node[anchor=west] {};
        \draw (2.4,2) node[anchor=south] {$u=\pm1$};
        \draw (0.6,2) node[anchor=south] {};
        \draw (0,1) node[anchor=east] {};
        %arrow
        %\draw [->] (2.1,1.5)--(2.1,1.8);
        %z
        \draw[color=blue] (0.5,0) node[anchor=north] {$K_1$};
        \draw[color=blue] (1.45,0.4) node[anchor=west] {$D_2$};
        \draw[color=blue] (2,1.5) node[anchor=west] {$1-K_1$};
        \draw[color=blue] (1.5,2) node[anchor=south] {$-1+K_1$};
        \draw[color=blue] (0.55,1.6) node[anchor=east] {$D_1$};
        \draw[color=blue] (0,0.5) node[anchor=east] {$-K_1$};
        %Omega
        \draw (1.85,1.85) node {$\Omega$};
    \end{tikzpicture}
\end{minipage}%
\begin{minipage}{.5\textwidth}
  \centering
  \begin{tikzpicture}[scale=2]
        %rhombus
        \draw (0,0)--(1,0)--(1,1)--(0,1)--(0,0);
        %coordinates
        %\draw (0,0) node[anchor=north] {$(0, 0, 0)$};
        %\draw (1,0) node[anchor=north] {$(1, 0, 0)$};
        %\draw (2,1) node[anchor=west] {$(2, 1, 1)$};
        %\draw (2,2) node[anchor=south] {$(2, 2, 1)$};
        %\draw (1,2) node[anchor=south] {$(1, 2, 1)$};
        %\draw (0,1) node[anchor=east] {$(0, 1, 0)$};
        %arrow
        %\draw [->] (2.1,1.5)--(2.1,1.8);
        %u
        \draw[color=blue] (1.4,1.4) node {$\pm1$};
        \draw[color=blue] (0.5,1.0) node[anchor=south] {$-1+K_2$};
        \draw[color=blue] (0,0.5) node[anchor=east] {$-K_2$};
        \draw[color=blue] (-0.4,-0.4) node {$0$};
        \draw[color=blue] (0.5,0.0) node[anchor=north] {$K_2$};
        \draw[color=blue] (1,0.5) node[anchor=west] {$1-K_2$};
        %Dotted lines
        \draw[dotted,thick] (0,0)--(-0.3,-0.3);
        \draw[dotted,thick] (1,1)--(1.3,1.3);
    \end{tikzpicture}
\end{minipage}
\caption{The boundary parameters $A_j, B_j$ from Figure \ref{fig:RhombicHoleSetup} substituted with $K_j$ according to symmetry. The ellipticity of $\gamma$ gives $K_2=1/2-K_1$. The parameter $\tau$ is removed from the inner boundary for improved readability. See Figure \ref{fig:SimIrregHex} for a simulation. See Subsection \ref{subsec:CentRhombicHole}.}
\label{fig:RhombicHoleSetup2}
\end{figure}
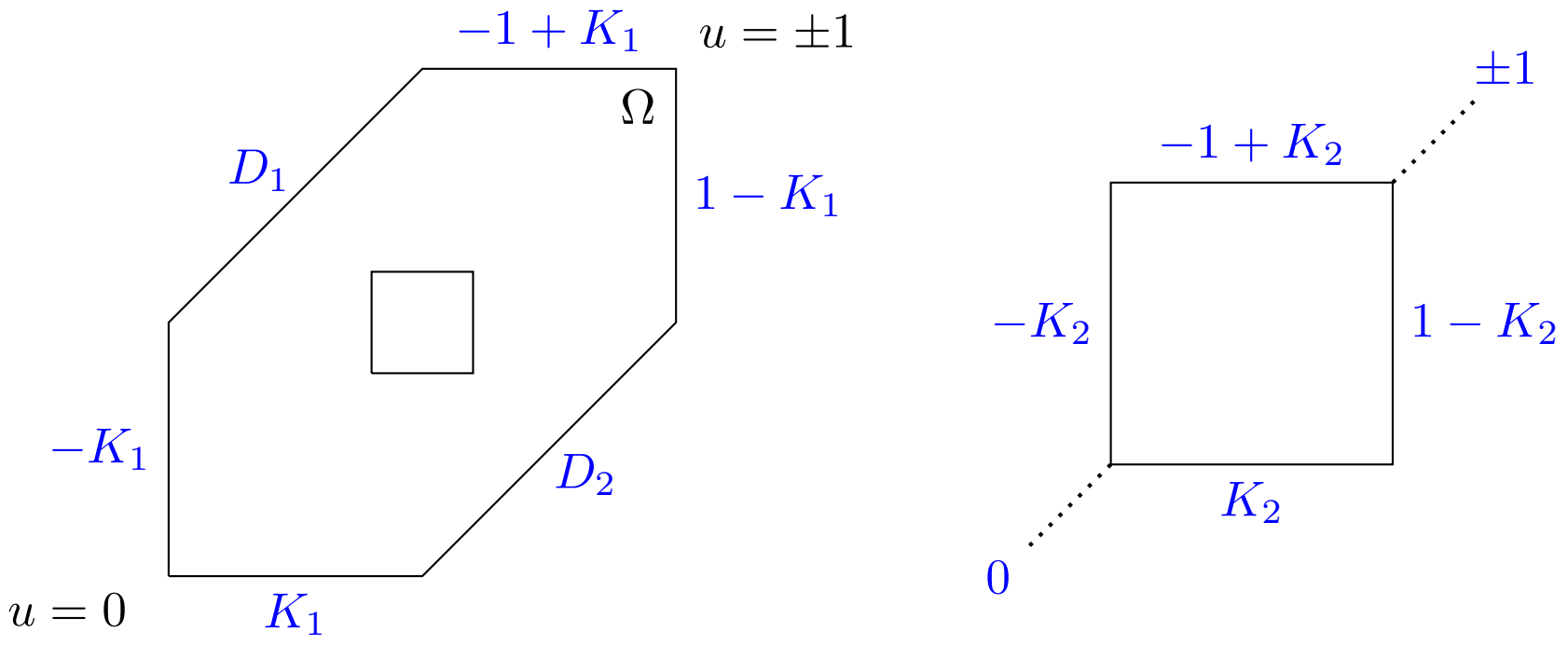

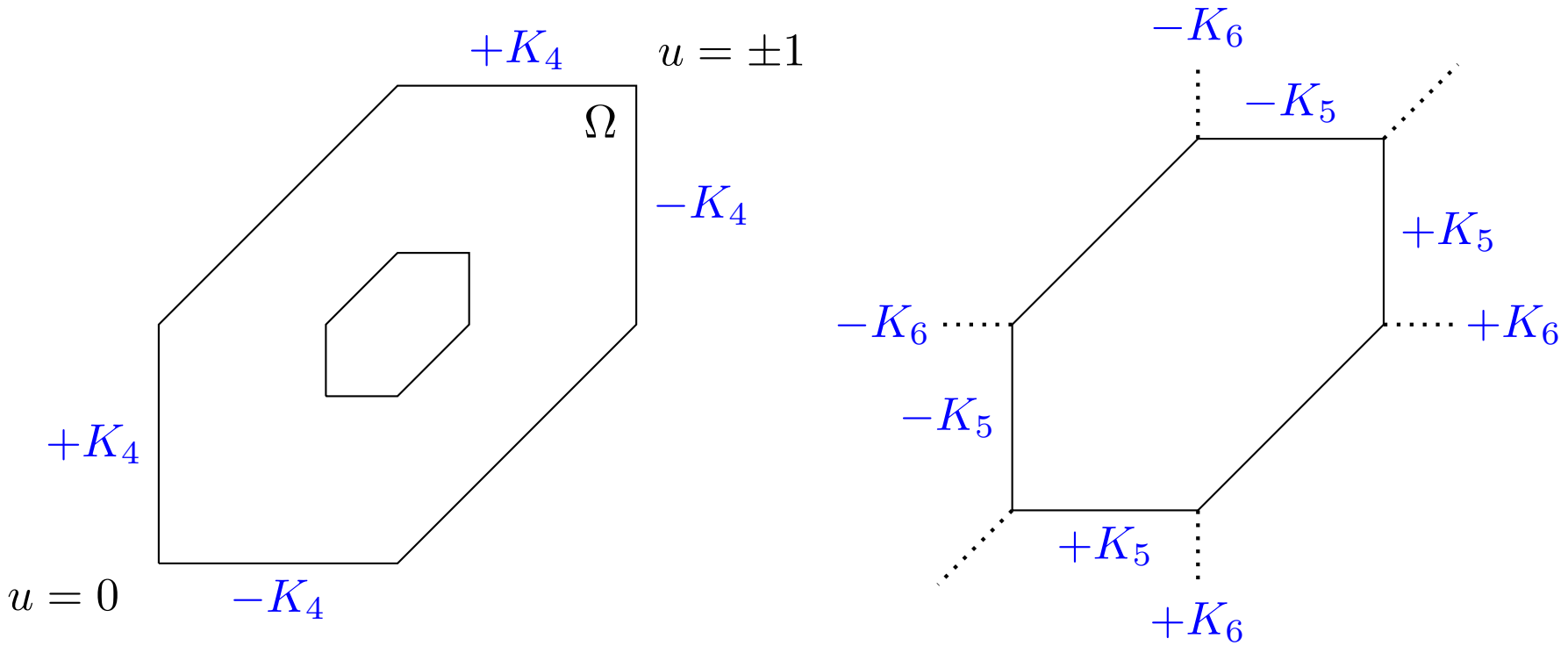
\begin{figure}
\centering
\begin{minipage}{.5\textwidth}
  \centering
  \begin{tikzpicture}[scale=1.8]
        %hexagon
        \draw (0,0)--(1,0)--(2,1)--(2,2)--(1,2)--(0,1)--(0,0);
        %inner hexagon
        \draw (0.7,0.7)--(1,0.7)--(1.3,1)--(1.3,1.3)--(1,1.3)--(0.7,1)--(0.7,0.7);
        %coordinates
        \draw (-0.4,0) node[anchor=north] {$u=0$};
        \draw (1.4,0) node[anchor=north] {};
        \draw (2,1) node[anchor=west] {};
        \draw (2.4,2) node[anchor=south] {$u=\pm1$};
        \draw (0.6,2) node[anchor=south] {};
        \draw (0,1) node[anchor=east] {};
        %arrow
        %\draw [->] (2.1,1.5)--(2.1,1.8);
        %z
        \draw[color=blue] (0.5,0) node[anchor=north] {$-K_4$};
        %\draw[color=blue] (1.45,0.4) node[anchor=west] {$D_2$};
        \draw[color=blue] (2,1.5) node[anchor=west] {$-K_4$};
        \draw[color=blue] (1.5,2) node[anchor=south] {$+K_4$};
        %\draw[color=blue] (0.55,1.6) node[anchor=east] {$-D_2$};
        \draw[color=blue] (0,0.5) node[anchor=east] {$+K_4$};
        %Omega
        \draw (1.85,1.85) node {$\Omega$};
    \end{tikzpicture}
\end{minipage}%
\begin{minipage}{.5\textwidth}
  \centering
  \begin{tikzpicture}[scale=1.4]
        %hexagon
        \draw (0,0)--(1,0)--(2,1)--(2,2)--(1,2)--(0,1)--(0,0);
        %coordinates
        %\draw (0,0) node[anchor=north] {$(0, 0, 0)$};
        %\draw (1,0) node[anchor=north] {$(1, 0, 0)$};
        %\draw (2,1) node[anchor=west] {$(2, 1, 1)$};
        %\draw (2,2) node[anchor=south] {$(2, 2, 1)$};
        %\draw (1,2) node[anchor=south] {$(1, 2, 1)$};
        %\draw (0,1) node[anchor=east] {$(0, 1, 0)$};
        %arrow
        %\draw [->] (2.1,1.5)--(2.1,1.8);
        %u
        %\draw[color=blue] (2.5,2.5) node {$\pm1+\tau$};
        \draw[color=blue] (1.5,2.0) node[anchor=south] {$-K_5$};
        \draw[color=blue] (1,2.6) node {$-K_6$};
        %\draw[color=blue] (0.25,1.65) node {$-D_4$};
        \draw[color=blue] (-0.7,1) node {$-K_6$};
        \draw[color=blue] (0,0.5) node[anchor=east] {$-K_5$};
        %\draw[color=blue] (-0.5,-0.5) node {$0+\tau$};
        \draw[color=blue] (0.5,0.0) node[anchor=north] {$+K_5$};
        \draw[color=blue] (1,-0.6) node {$+K_6$};
        %\draw[color=blue] (1.65,0.35) node {$D_4$};
        \draw[color=blue] (2.7,1) node {$+K_6$};
        \draw[color=blue] (2,1.5) node[anchor=west] {$+K_5$};
        %Dotted lines
        \draw[dotted,thick] (0,0)--(-0.4,-0.4);
        \draw[dotted,thick] (1,0)--(1,-0.4);
        \draw[dotted,thick] (2,1)--(2.4,1);
        \draw[dotted,thick] (2,2)--(2.4,2.4);
        \draw[dotted,thick] (1,2)--(1,2.4);
        \draw[dotted,thick] (0,1)--(-0.4,1);
    \end{tikzpicture}
\end{minipage}
\caption{The boundary of a hexagon with a hexagonal hole with parameters $K_4, K_5, K_6$ added to $A_j, B_j$ according to the three-fold symmetry. The parameter $K_5$ is a free parameter. See Subsection \ref{subsec:verticalHeightChange}.}
\label{fig:HeightChangeSetup}
\end{figure}

\begin{figure}
\centering
\begin{minipage}{.5\textwidth}
  \centering
  \begin{tikzpicture}[scale=1.8]
        %hexagon
        \draw (0,0)--(1,0)--(2,1)--(2,2)--(1,2)--(0,1)--(0,0);
        %rhombus
        \draw (0.8,0.8)--(1.2,0.8)--(1.2,1.2)--(0.8,1.2)--(0.8,0.8);
        %coordinates
        \draw (-0.4,0) node[anchor=north] {$u=0$};
        \draw (1.4,0) node[anchor=north] {};
        \draw (2,1) node[anchor=west] {};
        \draw (2.4,2) node[anchor=south] {$u=\pm1$};
        \draw (0.6,2) node[anchor=south] {};
        \draw (0,1) node[anchor=east] {};
        %arrow
        %\draw [->] (2.1,1.5)--(2.1,1.8);
        %z
        \draw[color=blue] (0.5,0) node[anchor=north] {$-K_4$};
        %\draw[color=blue] (1.45,0.4) node[anchor=west] {$D_2$};
        \draw[color=blue] (2,1.5) node[anchor=west] {$-K_4$};
        \draw[color=blue] (1.5,2) node[anchor=south] {$+K_4$};
        %\draw[color=blue] (0.55,1.6) node[anchor=east] {$-D_2$};
        \draw[color=blue] (0,0.5) node[anchor=east] {$+K_4$};
        %Omega
        \draw (1.85,1.85) node {$\Omega$};
    \end{tikzpicture}
\end{minipage}%
\begin{minipage}{.5\textwidth}
  \centering
  \begin{tikzpicture}[scale=2]
        %rhombus
        \draw (0,0)--(1,0)--(1,1)--(0,1)--(0,0);
        %coordinates
        %\draw (0,0) node[anchor=north] {$(0, 0, 0)$};
        %\draw (1,0) node[anchor=north] {$(1, 0, 0)$};
        %\draw (2,1) node[anchor=west] {$(2, 1, 1)$};
        %\draw (2,2) node[anchor=south] {$(2, 2, 1)$};
        %\draw (1,2) node[anchor=south] {$(1, 2, 1)$};
        %\draw (0,1) node[anchor=east] {$(0, 1, 0)$};
        %arrow
        %\draw [->] (2.1,1.5)--(2.1,1.8);
        %u
        %\draw[color=blue] (1.4,1.4) node {$\pm1+\tau$};
        \draw[color=blue] (0.5,1.0) node[anchor=south] {$-K_5$};
        \draw[color=blue] (0,0.5) node[anchor=east] {$-K_5$};
        %\draw[color=blue] (-0.4,-0.4) node {$0+\tau$};
        \draw[color=blue] (0.5,0.0) node[anchor=north] {$+K_5$};
        \draw[color=blue] (1,0.5) node[anchor=west] {$+K_5$};
        %Dotted lines
        \draw[dotted,thick] (0,0)--(-0.3,-0.3);
        \draw[dotted,thick] (1,1)--(1.3,1.3);
    \end{tikzpicture}
\end{minipage}
\caption{The boundary of a hexagon with a centered rhombic hole with parameters $K_4, K_5$ added to $A_j, B_j$ according to the three-fold symmetry. The parameter $K_5$ is a free parameter. See Subsection \ref{subsec:verticalHeightChange}.}
\label{fig:HeightChangeSetup2}
\end{figure}

\begin{figure}
\centering
\begin{minipage}{.5\textwidth}
  \centering
  \includegraphics[scale=0.1]{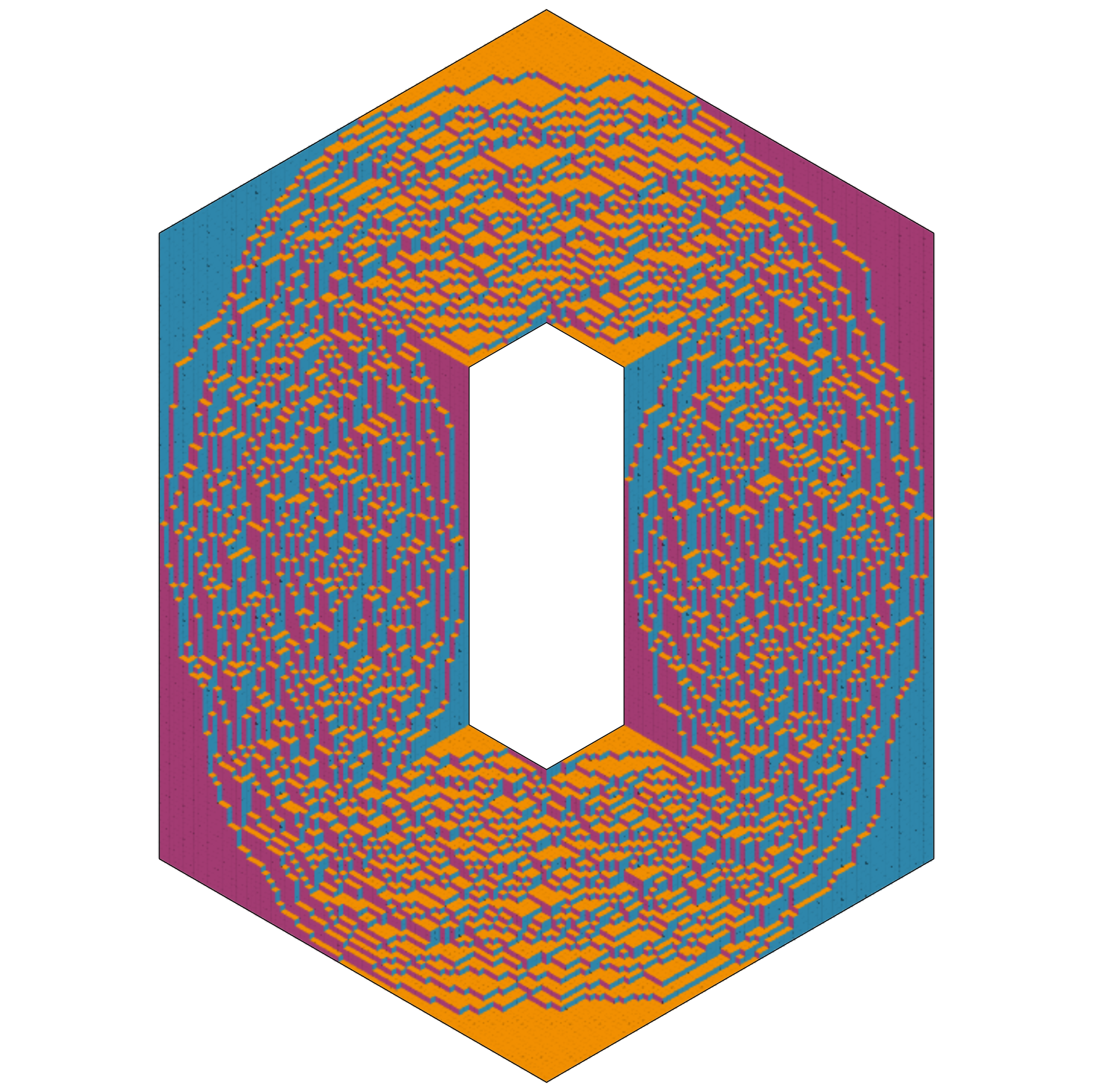}
\end{minipage}%
\begin{minipage}{.5\textwidth}
  \centering
  \includegraphics[scale=0.1]{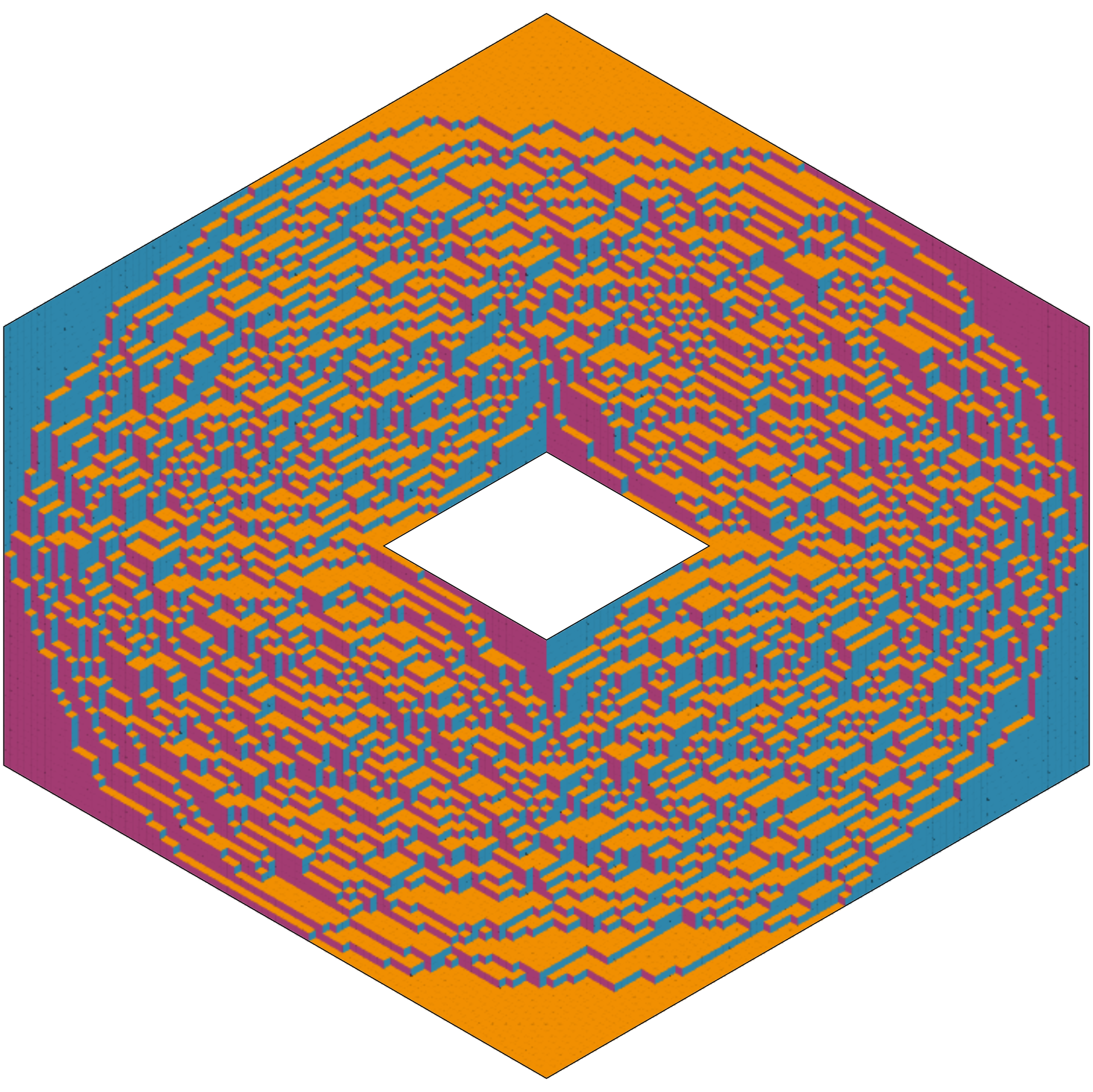}
\end{minipage}
\caption{Left: Uniform tiling of an irregular hexagon with a centered irregular hexagonal hole; see Subsection \ref{subsec:CentHexHole}. Right: Uniform tiling of an irregular hexagon with a centered rhombic hole; see Subsection \ref{subsec:CentRhombicHole}.}
\label{fig:SimIrregHex}
\end{figure}

\begin{figure}
\centering
\begin{minipage}{.5\textwidth}
  \centering
  \includegraphics[width=\linewidth]{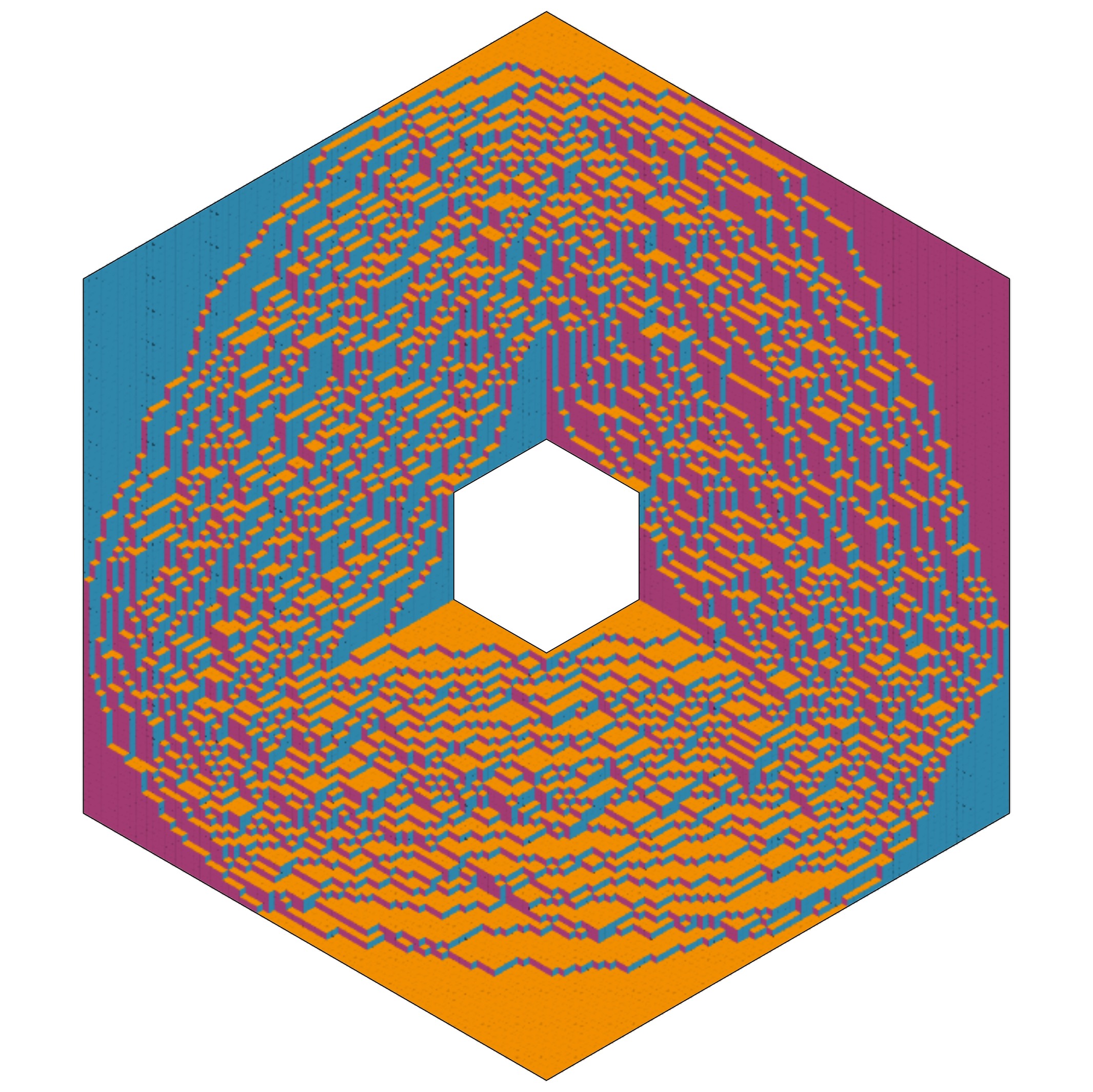}
\end{minipage}%
\begin{minipage}{.5\textwidth}
  \centering
  \includegraphics[width=\linewidth]{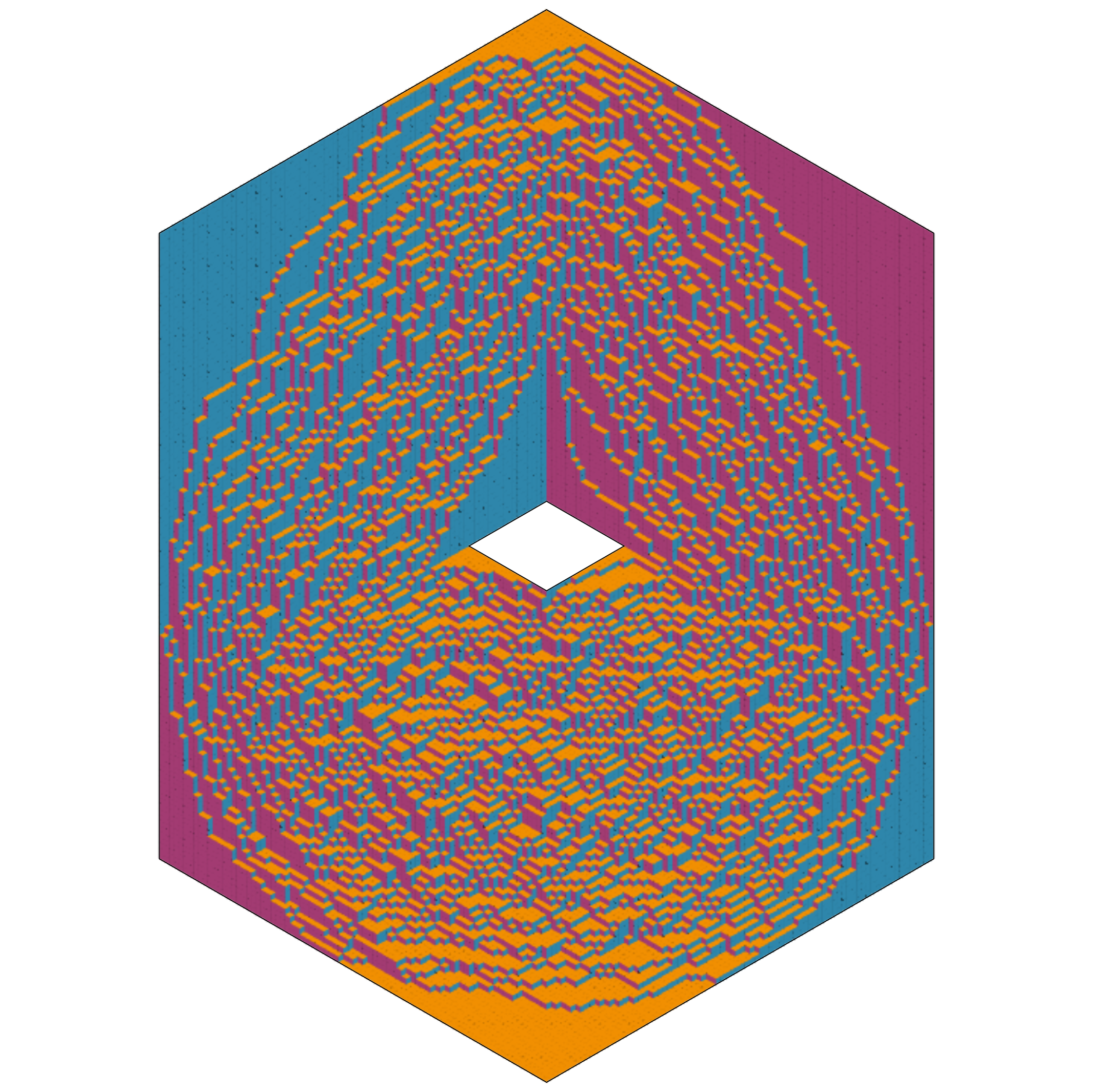}
\end{minipage}
\caption{Left: Regular hexagon with a centered regular hole, but with vertical height $1/3$ of the total height instead of $1/2$ as in Figure \ref{fig:SimRegHex}. Right: Irregular hexagon with a centered rhombic hole with vertical height 2/5. See Subsection \ref{subsec:verticalHeightChange}.}
\label{fig:SimIrregHexVertHeightChange}
\end{figure}

\begin{figure}
\centering
\begin{minipage}{.4\textwidth}
  \centering
  \includegraphics[width=0.9\linewidth]{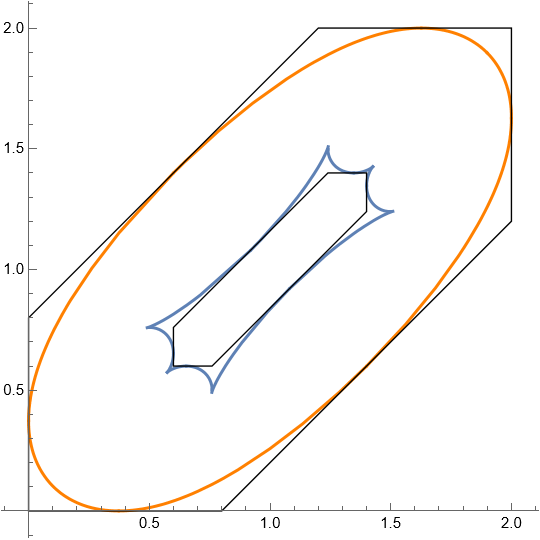}
\end{minipage}%
\begin{minipage}{.6\textwidth}
  \centering
  \includegraphics[width=0.9\linewidth]{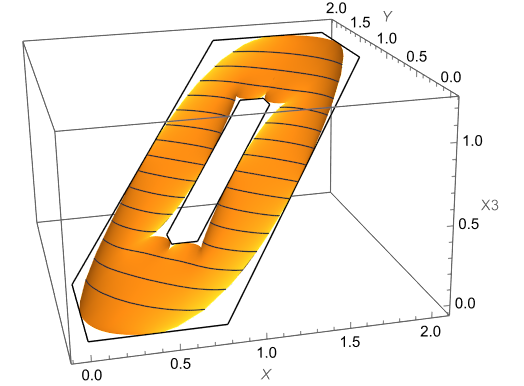}
\end{minipage}
\caption{The arctic curve $\partial\mathcal{L}$ of a uniform lozenge tiling of an irregular hexagon with a centered irregular hexagonal hole, and the corresponding height function in $\mathbb{R}^3$. See Figure \ref{fig:SimIrregHex} for a simulation.}
\label{fig:IrregHexHoleLimitshape}
\end{figure}

\begin{figure}
\centering
\begin{minipage}{.4\textwidth}
  \centering
  \includegraphics[width=0.9\linewidth]{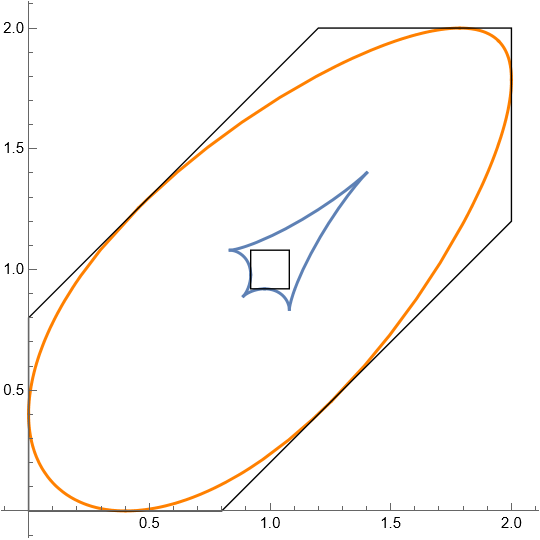}
\end{minipage}%
\begin{minipage}{.6\textwidth}
  \centering
  \includegraphics[width=0.9\linewidth]{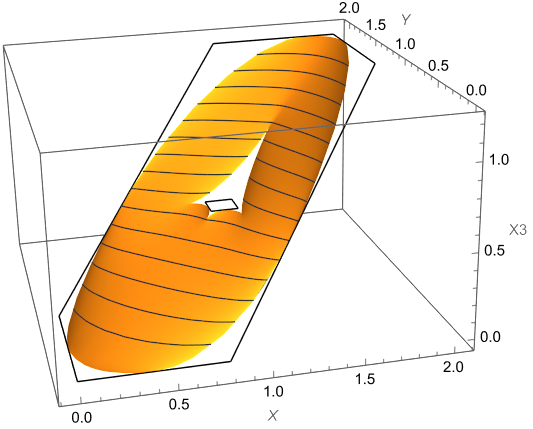}
\end{minipage}
\caption{Left: The arctic curve $\partial\mathcal{L}$ of an irregular hexagon with a centered rhombic hole whose vertical height has been decreased. Notice that the inner arctic curve does not touch every edge of the inner boundary, but extensions of them. Right: The corresponding height function in $\mathbb{R}^3$. The value $K_5=-0.22$ results in the vertical height change $r=-0.1146\ldots$. See Figure \ref{fig:SimIrregHexVertHeightChange} for a simulation.}
\label{fig:IrregHexRhombusPositionLimitshape}
\end{figure}

\begin{figure}
\centering
\begin{minipage}{.4\textwidth}
  \centering
  \includegraphics[width=0.9\linewidth]{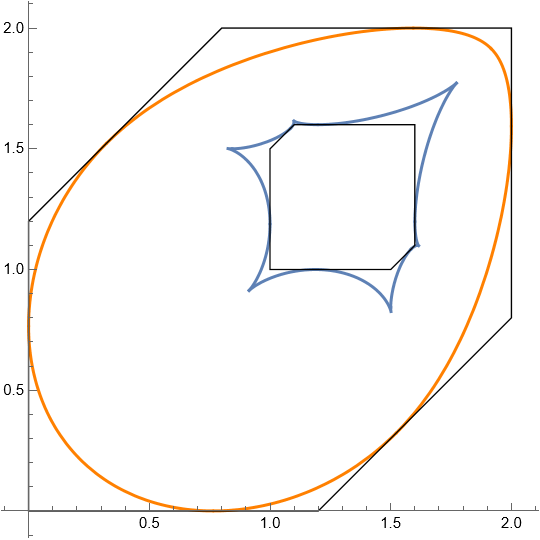}
\end{minipage}%
\begin{minipage}{.6\textwidth}
  \centering
  \includegraphics[width=0.9\linewidth]{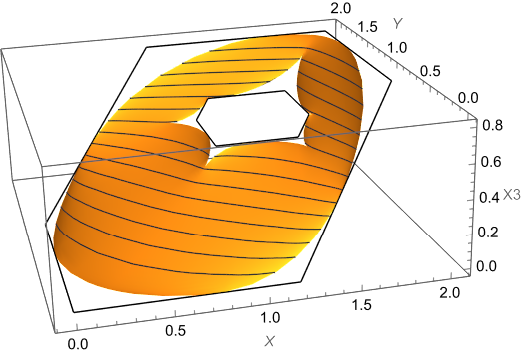}
\end{minipage}
\caption{Left: The arctic curve $\partial\mathcal{L}$ of an irregular hexagon with an irregular hexagonal hole whose position has been changed laterally ($d=0.3$) and vertically. Right: The corresponding height function in $\mathbb{R}^3$. The value $K_5=-0.08$ results in the vertical height change $r=-0.2037\ldots$.}
\label{fig:IrregHexHolePositionLimitshape2}
\end{figure}

\newpage
\section{Appendix: Tables}\label{app:tables}

\begin{table}[ht]
    \centering
    \resizebox{\textwidth}{!}{
    \begin{tabular}{cccccccc}
        \toprule
        $u$ & $(-1, A_1)$ & $(A_1, D_1)$ & $(D_1, B_1)$ & $(B_1, A_2)$ & $(A_2, D_2)$ & $(D_2, B_2)$ & $(B_2, 1)$\\
        \midrule
        $s$ & $0$ & $0$ & $1$ & $0$ & $0$ & $1$ & $0$ \\
        $t$ & $0$ & $1$ & $0$ & $0$ & $1$ & $0$ & $0$ \\
        $c$ & $2-T_{O}$ & $-T_{O}$ & $0$ & $0$ & $0$ & $-T_{O}$ & $2-T_{O}$\\
        \bottomrule
    \end{tabular}
    }
    \caption{Outer boundary conditions for a hexagon with a centered hexagonal hole. See Subsection \ref{subsec:CentHexHole}.}
    \label{tab:NonRegHexHoleOuter}
\end{table}

\begin{table}[ht]
    \centering
    \resizebox{\textwidth}{!}{
    \begin{tabular}{ccccccc}
        \toprule
        $u$ & $(-1, A_3)$ & $(A_3, B_3)$ & $(B_3, D_3)$ & $(D_3, A_4)$ & $(A_4, B_4)$ & $(B_4, 0)$\\
        \midrule
        $s$ & $0$ & $0$ & $1$ & $0$ & $0$ & $1$\\
        $t$ & $1$ & $0$ & $0$ & $1$ & $0$ & $0$\\
        $c$ & $\frac{-T_O-T_I}{2}$ & $1+L_I+\frac{-T_O-T_I}{2}$ & $\frac{-T_O+T_I}{2}$ & $\frac{-T_O-T_I}{2}$ & $1-L_I+\frac{-T_O+T_I}{2}$ & $\frac{-T_O+T_I}{2}$\\
        \midrule
        $u$ & $(0, A_5)$ & $(A_5, B_5)$ & $(B_5, D_4)$ &
        $(D_4, A_6)$ & $(A_6, B_6)$ & $(B_6, 1)$\\
        \midrule
        $s$ & $0$ & $0$ & $1$ & $0$ & $0$ & $1$\\
        $t$ & $1$ & $0$ & $0$ & $1$ & $0$ & $0$\\
        $c$ & $\frac{-T_O+T_I}{2}$ & $1-L_I+\frac{-T_O+T_I}{2}$ & $\frac{-T_O-T_I}{2}$ & $\frac{-T_O+T_I}{2}$ & $1+L_I+\frac{-T_O-T_I}{2}$ & $\frac{-T_O-T_I}{2}$\\
        \bottomrule
    \end{tabular}
    }
    \caption{Inner boundary conditions for a hexagon with a centered hexagonal hole. See Subsection \ref{subsec:CentHexHole}.}
    \label{tab:NonRegHexHoleInner}
\end{table}

\begin{table}[ht]
    \centering
    \begin{tabular}{crr}
        \toprule
        Parameter & \begin{tabular}{l}
            Cartesian boundary \\
            condition
        \end{tabular} & \begin{tabular}{l}
            Reduced parameterization\\
            condition 
        \end{tabular} \\
        \midrule
        $D_1$ & $-x+y-T_O=0$ & $\frac{C(D_1)}{B(D_1)}+T_O=0$\\
        $A_3$ & $y-1-L_I=0$ & $\frac{C(A_3)}{B(A_3)}+1+L_I=0$\\
        $B_3$ & $x-1-L_I+T_I=0$ & $\frac{C(B_3)}{A(B_3)}+1+L_I-T_I=0$\\
        $D_3$ & $-x+y-T_I=0$ & $\frac{C(D_3)}{B(D_3)}+T_I=0$\\
         \bottomrule
    \end{tabular}
    \caption{Boundary conditions imposed by $A_j, B_j, D_j$ on a hexagon with a centered hexagonal hole. See Subsection \ref{subsec:CentHexHole}.}
    \label{tab:NonRegHexHoleBoundaryconds}
\end{table}

\begin{table}[ht]
    \centering
    \resizebox{\textwidth}{!}{
    \begin{tabular}{cccccccc}
        \toprule
        $u$ & $(-1, A_1)$ & $(A_1, D_1)$ & $(D_1, B_1)$ & $(B_1, A_2)$ & $(A_2, D_2)$ & $(D_2, B_2)$ & $(B_2, 1)$\\
        \midrule
        $s$ & $0$ & $0$ & $1$ & $0$ & $0$ & $1$ & $0$ \\
        $t$ & $0$ & $1$ & $0$ & $0$ & $1$ & $0$ & $0$ \\
        $c$ & $2-T_{O}$ & $-T_{O}$ & $0$ & $0$ & $0$ & $-T_{O}$ & $2-T_{O}$\\
        \bottomrule
    \end{tabular}
    }
    \caption{Outer boundary conditions for a hexagon with a centered rhombic hole. See Subsection \ref{subsec:CentRhombicHole}.}
    \label{tab:RhombicHoleOuter}
\end{table}

\begin{table}[ht]
    \centering
    %\resizebox{\textwidth}{!}{
    \begin{tabular}{ccccccc}
        \toprule
        $u$ & $(-1, A_3)$ & $(A_3, B_3)$ & $(B_3, 0)$ & $(0, A_4)$ & $(A_4, B_4)$ & $(B_4, 1)$\\
        \midrule
        $s$ & $0$ & $0$ & $1$ & $0$ & $0$ & $1$  \\
        $t$ & $1$ & $0$ & $0$ & $1$ & $0$ & $0$  \\
        $c$ & $\frac{-T_O-T_I}{2}$ & $1-\frac{T_O}{2}$ & $\frac{-T_O+T_I}{2}$ & $\frac{-T_O+T_I}{2}$ & $1-\frac{T_O}{2}$ & $\frac{-T_O-T_I}{2}$\\
        \bottomrule
    \end{tabular}
    %}
    \caption{Inner boundary conditions for a hexagon with a centered rhombic hole. See Subsection \ref{subsec:CentRhombicHole}.}
    \label{tab:RhombicHoleInner}
\end{table}

\begin{table}[ht]
    \centering
    \begin{tabular}{crr}
        \toprule
        Parameter & \begin{tabular}{l}
            Cartesian boundary \\
            condition
        \end{tabular} & \begin{tabular}{l}
            Reduced parameteri-\\
            zation condition 
        \end{tabular} \\
        \midrule
        $D_1$ & $-x+y-T_O=0$ & $\frac{C(D_1)}{B(D_1)}+T_O=0$\\
        $A_3$ & $y-1-\frac{T_I}{2}=0$ & $\frac{C(A_3)}{B(A_3)}+1+\frac{T_I}{2}=0$\\
         \bottomrule
    \end{tabular}
    \caption{Boundary conditions imposed by $A_j, D_j$ on a hexagon with a centered rhombic hole. See Subsection \ref{subsec:CentRhombicHole}.}
    \label{tab:RhombicHoleBoundaryconds}
\end{table}

\begin{table}[ht]
    \centering
    \begin{tabular}{crr}
        \toprule
        Parameter & \begin{tabular}{l}
            Cartesian boundary \\
            condition
        \end{tabular} & \begin{tabular}{l}
            Reduced parameterization\\
            condition 
        \end{tabular} \\
        \midrule
        $D_1$ & $-x+y-T_O=0$ & $\frac{C(D_1)}{B(D_1)}+T_O=0$\\
        $D_1$ & & $\gamma(D_1)+1=0$\\
        $A_3$ & $y-1-L_I=0$ & $\frac{C(A_3)}{B(A_3)}+1+L_I=0$\\
        $B_3$ & $x-1-L_I+T_I=0$ & $\frac{C(B_3)}{A(B_3)}+1+L_I-T_I=0$\\
        $D_3$ & $-x+y-T_I=0$ & $\frac{C(D_3)}{B(D_3)}+T_I=0$\\
        $D_3$ & & $\gamma(D_3)+1=0$\\
        $A_4$ & $y-1+L_I-T_I=0$ & $\frac{C(A_4)}{B(A_4)}+1-L_I+T_I=0$\\
        $B_4$& $y-1+L_I=0$ & $\frac{C(B_4)}{A(B_4)}+1-L_I=0$\\
         \bottomrule
    \end{tabular}
    \caption{Boundary conditions imposed by $A_j, B_j, D_j$ on a hexagon with a hexagonal hole with varying vertical height. See Subsection \ref{subsec:verticalHeightChange}.}
    \label{tab:HexHoleHeightChangeBoundaryconds}
\end{table}

\begin{table}[ht]
    \centering
    \begin{tabular}{crr}
        \toprule
        Parameter & \begin{tabular}{l}
            Cartesian boundary \\
            condition
        \end{tabular} & \begin{tabular}{l}
            Reduced parameteri-\\
            zation condition 
        \end{tabular} \\
        \midrule
        $D_1$ & $-x+y-T_O=0$ & $\frac{C(D_1)}{B(D_1)}+T_O=0$\\
        $D_1$ & & $\gamma(D_1)+1=0$\\
        $A_3$ & $y-1-\frac{T_I}{2}=0$ & $\frac{C(A_3)}{B(A_3)}+1+\frac{T_I}{2}=0$\\
        $B_3$ & $x-1+\frac{T_I}{2}=0$ & $\frac{C(B_3)}{A(B_3)}+1-\frac{T_I}{2}=0$\\
         \bottomrule
    \end{tabular}
    \caption{Boundary conditions imposed by $A_j, B_j, D_j$ on a hexagon with a centered rhombic hole with varying vertical height. See Subsection \ref{subsec:verticalHeightChange}.}
    \label{tab:RhombicHoleHeightChangeBoundaryconds}
\end{table}

\end{document}